\documentclass[11pt,a4paper]{amsart}
\usepackage[T1]{fontenc}
\ifdefined\XeTeXversion\else\usepackage[utf8]{inputenc}\fi
\usepackage{lmodern,microtype,mathtools,amssymb,amsmath}
\usepackage[hmargin=21mm,vmargin=20mm]{geometry}
\usepackage{enumitem}
\usepackage{comment}
\usepackage{xcolor}

\usepackage{tikz}
\usetikzlibrary{arrows.meta,decorations.markings,decorations.pathreplacing}
\definecolor{orbitink}{RGB}{20,70,111}
\definecolor{sectionink}{RGB}{153,69,20}
\tikzset{
  proof picture/.style={font=\footnotesize, line cap=round, line join=round,
    line width=.53pt, >={Stealth[length=4.5pt,width=3.6pt]},inner sep=1.6pt},
  orbit/.style={draw=orbitink,line width=1.18pt},
  auxiliary/.style={draw=black!57,line width=.43pt},
  marked path/.style args={#1}{postaction={decorate},
    decoration={markings,mark=at position #1 with
      {\arrow{Stealth[length=5.4pt,width=4.8pt]}}}},
  span brace/.style={decorate,decoration={brace,amplitude=3.5pt}},
  guide/.style={draw=black!55,dash pattern=on 2pt off 2pt,line width=.46pt}
}
\usepackage[colorlinks=true,linkcolor=blue!40!black,citecolor=blue!40!black,urlcolor=blue!40!black]{hyperref}

\newtheorem{theorem}{Theorem}[section]
\newtheorem{theoremintro}{Theorem}

\newtheorem{corollaryintro}[theoremintro]{Corollary}

\newtheorem{lemma}[theorem]{Lemma}
\newtheorem{proposition}[theorem]{Proposition}
\newtheorem{corollary}[theorem]{Corollary}

\theoremstyle{definition}
\newtheorem{definition}[theorem]{Definition}
\newtheorem{remark}[theorem]{Remark}

\numberwithin{equation}{section}

\newcommand{\T}{\mathbb T}
\newcommand{\R}{\mathbb R}
\newcommand{\Z}{\mathbb Z}
\newcommand{\C}{\mathbb C}
\newcommand{\A}{\mathbb A}
\newcommand{\ii}{\mathrm i}
\newcommand{\dd}{\,d}
\newcommand{\e}{\varepsilon}
\newcommand{\norm}[1]{\left\|#1\right\|}
\DeclareMathOperator{\dist}{dist}
\DeclareMathOperator{\supp}{supp}
\DeclareMathOperator{\Id}{Id}
\setlist[enumerate]{label=\textnormal{(\roman*)},leftmargin=2em,itemsep=4pt}
\allowdisplaybreaks[2]
\newcommand{\St}{\Sigma_t}
\newcommand{\Sx}{\Sigma_x}
\newcommand{\wh}{\widehat}
\newcommand{\std}{\omega_{\rm st}}

\newcommand{\sph}{\mathbb S^3}
\title[The Hamiltonian Seifert conjecture in dimension four]{A smooth counterexample to the Hamiltonian \mbox{Seifert conjecture in dimension four}}
\author[\'A. Gonz\'alez-Prieto]{\'Angel Gonz\'alez-Prieto}
\address{Department of Algebra, Geometry and Topology, Facultad de Ciencias Matem\'aticas, Universidad Complutense de Madrid, 28040 Madrid, Spain, and Instituto de Ciencias Matem\'aticas (CSIC-UAM-UCM-UC3M), 28049 Madrid, Spain}
\email{angelgonzalezprieto@ucm.es}

\thanks{The joint AEI--DFG project AQUACELL supports A.G.-P. and E.M.
through grant PCI2024-155042-2 and A.G.-P. and D.P.-S. through grant
PCI2024-155062-2. E.M. and I.R. are also supported by the INTERGAP
project PID2023-146936NB-I00 (MCIU/AEI/10.13039/501100011033/FEDER, UE).
A.G.-P. acknowledges partial support from grant PID2024-156578NB-I00
(MICIU/AEI/10.13039/501100011033/FEDER, EU).
E.M. further acknowledges support from the 2021 ICREA Acad\`emia Prize,
the 2026 AGAUR Acad\`emia Excel\textperiodcentered{}l\`encia Award,
the AGAUR grant 2025SGR00878 (GEOMVAP) and the Severo Ochoa and
Mar\'{\i}a de Maeztu Programme (CEX2020-001084-M).
E.M. also gratefully acknowledges OpenAI and Anthropic for providing
access to frontier AI models through the
\emph{ChatGPT for Academic Researchers} programme and the
\emph{Claude Team plan for Scientists}, respectively.
D.P.-S. is supported by the ICMAT--Severo Ochoa grant CEX2023-001347-S
and grants PID2025-168410NB-I00 and PID2022-136795NB-I00,
all funded by MCIN/AEI/10.13039/501100011033.
I.R. is supported by a fellowship from ``La Caixa'' Foundation (ID 100010434) with code LCF/BQ/PFA25/11000070.}
\author[E. Miranda]{Eva Miranda}
\address{Laboratory of Geometry and Dynamical Systems \& SYMCREA, Department of Mathematics, EPSEB, Universitat Polit\`ecnica de Catalunya--IMTech, Barcelona, Spain, and Centre de Recerca Matem\`atica, Campus de Bellaterra, Edifici C, 08193 Bellaterra, Barcelona, Spain}
\email{eva.miranda@upc.edu}
\author[D. Peralta-Salas]{Daniel Peralta-Salas}
\address{Instituto de Ciencias Matem\'aticas, Consejo Superior de Investigaciones Cient\'ificas, 28049 Madrid, Spain}
\email{dperalta@icmat.es}
\author[I. Ramos]{Isaac Ramos}
\address{Department of Mathematics, ETH Z\"urich, 8006 Z\"urich, Switzerland \& SYMCREA research unit at Universitat Polit\`{e}cnica de Catalunya, 08028 Barcelona, Spain}
\email{iramos@ethz.ch}

\date{}

\hypersetup{pdftitle={A smooth counterexample to the Hamiltonian Seifert conjecture in dimension four},pdfauthor={Angel Gonzalez-Prieto, Eva Miranda, Daniel Peralta-Salas, Isaac Ramos}}

\begin{document}
\raggedbottom
\begin{abstract}

We disprove the smooth Hamiltonian Seifert
conjecture in dimension four. The proof rests on the construction
and symplectic realization of a smooth volume-preserving
aperiodic plug over a punctured torus.
A single insertion of this plug into an irrational
ellipsoid in standard $\R^4$ eliminates both of its closed
characteristics without creating new ones. The resulting
three-sphere is a regular energy level of a proper $C^\infty$
Hamiltonian that can be chosen arbitrarily $C^0$-close to the
defining quadratic form. As a consequence, we also disprove the
smooth volume-preserving Seifert conjecture on $\mathbb S^3$
for any prescribed volume form. The key dynamical ingredient is a smooth
area-preserving diffeomorphism of the cylinder which moves
every point vertically upwards near both ends, yet admits
a bounded orbit and has no periodic points. Finally, the trap underlying our plug provides
a negative answer to a question of Colin and Honda.
For every compact connected oriented surface $S$ of positive
genus with nonempty boundary, we construct an adapted contact
form on the product sutured manifold $S\times[0,1]$ whose
Reeb flow has trapped orbits but no periodic orbits.

\end{abstract}
\maketitle

\section{Introduction}\label{intro}

Must every nowhere vanishing continuous vector field on the three-sphere
$\sph$ have a closed integral curve? Seifert~\cite[\S\,5]{Seifert}
asked this question in 1950. An affirmative answer came to be known
as the \emph{Seifert conjecture}. Seifert himself proved that at least one periodic orbit
exists for every smooth vector field that is close enough to the Hopf flow. To address this problem, in 1966 Wilson~\cite{Wilson} introduced the idea of a \emph{plug}: to break a periodic orbit, one modifies the flow in a box so as to
trap the trajectory entering along this orbit, and trajectories that pass
through the box must exit just where the original ones would have.
The difficulty is to avoid creating new periodic orbits \emph{inside}
the box. In dimension three Wilson's plug has precisely two, but his idea of a plug turned out to be extremely fruitful.

The first counterexample to the Seifert conjecture was obtained by
Schweitzer~\cite{Sch}, who replaced the two periodic orbits of Wilson's plug by two minimal sets
of Denjoy type in a plug over a punctured torus. His example,
published in 1974, is of class $C^1$. Harrison~\cite{Harrison}
raised the regularity to $C^2$ in 1988. Finally, Krystyna Kuperberg~\cite{KK}
settled the smooth case in her celebrated 1994 paper. Her idea was to use the plug
to break its own periodic orbits. She did this by inserting portions
of a modified Wilson plug back into itself. Greg and
Krystyna Kuperberg~\cite{GKK} subsequently gave a real analytic
counterexample.

Concerning the volume-preserving case, in their 1994 book, Hofer and Zehnder~\cite[p.~21]{HZ} discuss two questions
that remained open. For a smooth non-vanishing volume-preserving flow on
$\sph$, almost every point returns arbitrarily close to its initial
position. Must some point return \emph{exactly}? The second question
concerns Hamiltonian flows. Must every compact regular energy surface
in standard $\R^{2n}$ carry a periodic orbit? Since the Hamiltonian
flow on such a surface preserves a smooth volume form, a single
aperiodic energy surface in $\R^4$ diffeomorphic to $\sph$ would
answer both questions at once. Two pages after posing the Hamiltonian question, Hofer and
Zehnder~\cite[p.~23]{HZ} state the almost existence theorem: almost every nonempty regular level of a smooth proper Hamiltonian
on standard $\R^{2n}$ carries a periodic orbit (here \emph{almost
every} refers to the energy). They proved existence
for a dense set of energies and Struwe~\cite{Struwe} for a set of
full measure (see~\cite[p.~119]{HZ} and~\cite[Remark~2.3]{GG}).
The \emph{Hamiltonian Seifert conjecture} asks whether one can omit
the word \emph{almost}.

As Matsumoto observed~\cite{HRP}, Krystyna Kuperberg's plug
traps an open set of entering trajectories, and therefore it cannot be used to construct a volume-preserving plug. Later, by modifying Schweitzer's plug, Greg Kuperberg~\cite{GK} obtained a $C^1$ volume-preserving
counterexample. In his 1994 Bourbaki lecture~\cite{Ghys}, Ghys asked whether
the conjecture might hold for smooth volume-preserving flows on~$\sph$. This was revisited by Krystyna Kuperberg in her 1998 ICM address~\cite[\S\,3.4, p.~835]{KKICM}, where she
emphasized the difficulty of constructing even a $C^2$ volume-preserving
aperiodic plug in dimension three.

Concerning the Hamiltonian setting, the first smooth counterexamples, obtained independently by
Ginzburg~\cite{Gi1} and Herman~\cite{Her} in 1994, required at least
eight dimensions. In dimension six, Herman obtained examples of class
$C^{3-\varepsilon}$ for every $0<\varepsilon<1$.
Ginzburg built his Hamiltonian plug around the horocycle flow on the
unit cotangent bundle of a closed hyperbolic surface. All its orbits
are dense. In 1997 Ginzburg~\cite{Gi2} proved the symplectic
embedding theorem needed to carry out this construction smoothly in
$\R^6$.
Kerman~\cite{Ker} later gave a different construction in all
dimensions at least six.

Only the case of two degrees of freedom remained. In $\R^4$ the
flow box itself is three-dimensional, so it cannot contain the
closed three-manifold on which the horocycle flow lives. In singling
out this case, Herman~\cite{Her} referred the reader to Greg
Kuperberg's work on volume-preserving flows. In their 2003 paper, Ginzburg and G\"urel~\cite[Theorem~2.2]{GG} drew on ideas of
Schweitzer and Greg Kuperberg to construct a proper $C^2$ Hamiltonian
on $\R^4$ with an aperiodic regular level diffeomorphic to $\sph$.
Here the loss of one derivative in passing from the Hamiltonian to
its vector field is crucial. The Denjoy diffeomorphism of the circle
in their plug is of class $C^{1,\beta}$ for every $0<\beta<1$.
Denjoy's theorem rules out $C^2$ regularity for such a map
(see~\cite[Lemma~6.1 and Remark~6.2]{GG}).

In this article we disprove the smooth Hamiltonian
Seifert conjecture in dimension four. Our approach relies on a
result in two-dimensional conservative dynamics which may be of
independent interest (see Proposition~\ref{cylinder}). We construct
a smooth area-preserving diffeomorphism of the cylinder
$\mathbb T\times\mathbb R$ which moves every point vertically
upwards outside a compact set, yet admits a bounded orbit and
has no periodic points. The key idea is to construct a sequence of diffeomorphisms whose least periods tend to infinity while
retaining a periodic orbit in a fixed compact set. In the
limit we obtain the desired aperiodic diffeomorphism.
Its suspension provides the starting point for the construction of a smooth volume-preserving aperiodic plug in dimension three. We remark that the smooth symplectic plug used by
V.~L.~Ginzburg and B.~Z.~G\"urel in their work on leafwise
intersections has precisely two periodic orbits, just like Wilson's
three-dimensional plug, see~\cite[\S\,1.3 and Lemma~2.2]{GG2}.

In order to state the theorem, we recall that, on a symplectic manifold $(M,\omega)$, we define the Hamiltonian
vector field of $H\in C^\infty(M)$ by $\iota_{X_H}\omega=-dH$.
On a regular level $N$, $X_H$ spans the characteristic line field
$\ker(\omega|_N)$. The following is our main result. In the statement below, we identify $\R^4$ with $\C^2$ by setting
$w_j=x_j+\ii y_j$ and endow it with the standard symplectic form
$\std=dx_1\wedge dy_1+dx_2\wedge dy_2$.

\begin{theoremintro}[Hamiltonian Seifert conjecture]\label{ham}
Fix an irrational number $\alpha>1$, and consider the quadratic form on $\R^4 = \C^2$,
\[
      Q(w_1, w_2):=\frac{1}{2}\big(|w_1|^2+\alpha|w_2|^2\big).
\]
For every $\varepsilon>0$ there is a proper Hamiltonian function $H\in C^\infty(\R^4)$ satisfying
\[
        \norm{H-Q}_{C^0}<\varepsilon\quad \textrm{ and } \quad H=Q \text{ on }\{(w_1, w_2) \in \R^4 \,\mid\, |Q(w_1,w_2)-\alpha/2|\ge\varepsilon\},
\]
and having the following properties:
\begin{enumerate}
    \item $N = H^{-1}(\alpha/2)$ is a regular level diffeomorphic to $\sph$.
    \item $X_H$ has no closed orbits on $N$.
    \item The only critical point of $H$ is a nondegenerate minimum at the origin.
\end{enumerate}
\end{theoremintro}

The construction in Theorem~\ref{ham} relies on a compactly
supported perturbation of $Q$, a feature incompatible with
real analyticity. In a companion paper~\cite{GMPRanalytic},
we give a geometric construction of a real-analytic
counterexample to the Hamiltonian--Seifert conjecture.
\begin{remark}
We may take $\alpha$ arbitrarily close to $1$ and $\varepsilon$ arbitrarily
small. All nonempty regular levels of $H$ are diffeomorphic to $\sph$.
Indeed, this holds for large energies, where $H$ agrees with $Q$,
and $H$ is proper with no critical points above its minimum.
Almost every one of these three-spheres carries a periodic orbit.
On the sphere $N$ almost every point is recurrent, yet no point
is periodic.
\end{remark}

It is straightforward to check that the level $N$ also settles the smooth volume-preserving Seifert
conjecture on $\sph$ (for any prescribed volume form in view of Moser's theorem). Compare with the generalized Weinstein conjecture~\cite[\S\,6, p.~26]{FMPO}, which is
a reformulation of the singular Weinstein conjecture of Miranda and
Oms~\cite{MO}.

\begin{corollaryintro}[Volume-preserving Seifert conjecture]\label{vol}
For every smooth volume form $\Omega$ on $\sph$ there is a nowhere vanishing
$C^\infty$ vector field preserving $\Omega$ and having no periodic orbits.
\end{corollaryintro}
\begin{remark}
Corollary~\ref{vol} extends to every closed oriented three-manifold.
Indeed, Greg Kuperberg~\cite[\S\,3, Theorem~2 and Lemma~5]{GK} constructed a
smooth nonsingular volume-preserving flow with only finitely many
periodic orbits on any such manifold.
Take disjoint flow boxes, one on each of these orbits. As in
Section~\ref{transverse}, working with the bridge immersion construction
of~\cite[Fig.~3]{GK}, we can place a transverse punctured torus
in each box, match the transverse area forms up to a constant and
arrange that the given orbit enters the plug at a trapped point.

More precisely, if $Y$ is the original field and $\Omega$ its invariant
volume form, replace $\iota_Y\Omega$ in each thickening by the
corresponding constant multiple of the two-form~\eqref{eq:plug-form}
of the plug. The forms agree near the boundary, so the resulting
closed two-form of rank two defines a nonsingular $\Omega$-preserving
field by contraction with $\Omega$. The entry-exit condition rules out
closed orbits as in Section~\ref{completion}, and a positive change of speed
then gives any prescribed volume form.
\end{remark}

Let us conclude with two comments. First, in view of~\cite[Proposition~4.2 and Theorem~4.6]{PRT}, i.e.,
that the vector field inside a volume-preserving plug is neither
geodesible nor Eulerizable, we infer that our construction yields a volume-preserving vector field that cannot be a stationary solution to the Euler equations of hydrodynamics for any Riemannian metric. 

Second, the aperiodic trap obtained before
Wilson's reflection provides a negative answer to a question
of Colin and Honda~\cite[Problem~4.8]{CH}. Indeed, for every
compact connected oriented surface $S$ of positive genus with
nonempty boundary, we use this trap to construct an adapted
contact form on the product sutured manifold $S\times[0,1]$
whose Reeb flow has trapped orbits but no periodic orbits.

\section{Structure of the article and outline of the proof of the main theorem}

We start with the Hamiltonian flow of the quadratic Hamiltonian $Q$ on the irrational ellipsoid $M_0=Q^{-1}(\alpha/2)$. Since this flow is given by
\[
(w_1,w_2)\longmapsto(e^{it}w_1,e^{i\alpha t}w_2),
\]
its only closed orbits are the two coordinate circles. Following Wilson's approach to disprove the Seifert conjecture, we use an \emph{aperiodic plug} to break these two periodic orbits without creating new ones. In order to achieve this, we construct the first smooth volume-preserving aperiodic plug in dimension three. Roughly speaking, a plug is a modification of the vertical flow on a product $\Sigma\times[a,b]$ which traps some of the trajectories entering through the lower face and ensures that every traversing trajectory exits directly above its entry point. In our case, $\Sigma$ is a punctured torus that we place transverse to the flow and meeting both coordinate circles, breaking the two closed orbits by trapping them inside.

The key ingredient to construct this plug is a smooth area-preserving diffeomorphism of the cylinder $\mathbb T\times\mathbb R$ whose existence is established in Proposition~\ref{cylinder}. This map has no periodic points, admits a bounded orbit, and moves every point vertically upwards near the two ends of the cylinder. The existence of a bounded orbit, together with a simple connectedness argument, shows that on every horizontal circle sufficiently far down the cylinder there is a point whose forward orbit never escapes through the upper end. In Section~\ref{hamproof} we construct the plug assuming Proposition~\ref{cylinder}, whose proof we postpone to Sections~\ref{cylinderproof} and~\ref{realization}. Specifically, in order to construct the plug, we suspend the aforementioned diffeomorphism, so that we obtain a volume-preserving flow on a thickened torus with trapped trajectories and no periodic orbits. We then straighten the flow near the boundary and remove a small tube of traversing trajectories to obtain a trap over a punctured torus. Finally, using Wilson's trick, we glue the trap to a reflected copy with the flow reversed. This ensures that every trajectory traversing the plug exits directly above its entry point. 

In Section~\ref{embed} we explain how to insert the plug into the ellipsoid. Recall that the characteristic foliation of a hypersurface is determined by the restriction of the ambient symplectic form. On the other hand, contracting the volume form of the plug with its vector field gives a closed two-form whose kernel is spanned by the vector field itself. We thus look for a deformation of a small portion of the ellipsoid such that the restriction of the ambient symplectic form to the deformed portion pulls back to a positive constant multiple of this two-form. A first attempt would be to deform the ellipsoid in the energy direction. This, however, introduces an unwanted term in the pullback. The key observation is that by changing an angular coordinate at the same time we can cancel this term exactly. Moreover, the angular displacement can remain large even when the change in energy is arbitrarily small, allowing us to choose the resulting Hamiltonian arbitrarily $C^0$-close to the original one. To complete the proof of Theorem~\ref{ham}, it remains to see why the insertion of the plug does not create new closed characteristics. Since the plug itself contains no periodic orbits and every traversing trajectory resumes its original course upon leaving it, any closed characteristic of the deformed ellipsoid would have to coincide outside the plug with one of the two coordinate circles. But we have chosen the position of the plug precisely so that the trajectories along both circles enter the plug and never leave, so we can conclude that the new flow is aperiodic.

The following two sections deal with the proof of Proposition~\ref{cylinder}, which is the main dynamical ingredient of our construction. In Section~\ref{cylinderproof} we explain how to obtain a diffeomorphism of the cylinder with a bounded orbit but without periodic points and prove the proposition up to a technical lemma that is postponed to Section~\ref{realization}. The strategy to obtain the desired diffeomorphism is to construct a sequence of diffeomorphisms, each having a periodic orbit contained in the same compact region of the cylinder. By compactness, in the limit we obtain a bounded  orbit from these periodic orbits. Simultaneously, at each step we exclude periods below an increasing threshold in a whole closed neighborhood of the corresponding diffeomorphism. By choosing all subsequent approximations in this neighborhood and letting the threshold tend to infinity, we ensure that the limiting diffeomorphism has no periodic orbits. 

To increase the least period while retaining a periodic orbit in a fixed compact set, we compare two return maps of the same flow. Consider a volume-preserving flow on $\mathbb T^2\times\mathbb R$, with coordinates $(t,x,y)$, such that $\dot t=1$ and $\dot x$ is bounded from below by a positive constant. In this setting, we have two natural transverse sections,
\[
\Sigma_t=\{t=0\},\qquad \Sigma_x=\{x=0\}.
\]
Roughly speaking, given one of the diffeomorphisms under consideration, we reproduce its dynamics on a thin band of $\Sigma_x$ and take as our new diffeomorphism the return map to $\Sigma_t$.  To understand why this allows us to increase the least period, observe that while the return time to $\Sigma_t$ is one, returning to $\Sigma_x$ requires a full turn in the $x$ coordinate, which may take a very long time. We exploit this difference by making the motion in the $x$ direction sufficiently slow that, between two consecutive visits to $\Sigma_x$, a closed trajectory crosses $\Sigma_t$ several times. Now, the period of the orbit induced by a closed trajectory on a transverse section is simply the number of times it meets that section before closing up. Thus the same closed trajectory gives rise to a periodic orbit of much larger period on $\Sigma_t$ than on $\Sigma_x$.  

There are, however, two difficulties in carrying out this construction, which are addressed in Section~\ref{realization}. The first is that, while the previous argument allows us to produce a periodic orbit of large period, we want to increase the \emph{least} period of the diffeomorphism. Indeed, we have only prescribed the return map to $\Sigma_x$ on a thin band, and a priori there could be other closed trajectories which never meet this band.  To rule out this possibility, we design the flow outside the band so that each return to $\Sigma_x$ takes a point strictly higher up the cylinder. Thus every bounded trajectory of the flow must always meet $\Sigma_x$ inside the band, where we control the return map.

The second difficulty is to reproduce the prescribed dynamics on $\Sigma_x$ while keeping the return map to $\Sigma_t$ arbitrarily close to a fixed reference map, which we require for the convergence of our sequence of diffeomorphisms. Here we take advantage again of the difference between the two return times. We set up a region where the motion in $x$ is sufficiently slow. There, a very small change in the angular speed may have little effect on the motion during one unit of time but still cause a considerable delay in completing a full turn in $x$. The crucial observation is that, since $t$ is an angular coordinate on $\Sigma_x$, changing the time at which a trajectory returns to this section is equivalent to changing the angular position at which it returns. We can use this idea to produce a large angular displacement by a very small perturbation of the flow. In the case of the vertical coordinate, the idea is simply to rescale the thin band on $\Sigma_x$ to its original size, so that even very small vertical displacements are magnified. 

Another difficulty that appears when trying to exploit these two observations is that a perturbation which is small in the $C^0$ topology may have very large derivatives. To overcome this problem,  we decompose the prescribed Hamiltonian diffeomorphism into simpler motions. By making the delay depend only on the height we obtain a horizontal shear, while a vertical displacement depending only on the angular coordinate gives a vertical shear. The advantage of working with shears is that each of these motions depends on a single coordinate, allowing us to choose the angular speed independently for each of them and control the derivatives of the perturbation. We can then approximate the desired dynamics to arbitrarily high order and recover them exactly by introducing a small Hamiltonian correction.

Finally, in Section~\ref{contact} we return to the construction of the plug. Stopping just before Wilson's reflection, we obtain a trap whose trajectories can be realized, up to a change of speed, as the orbits of a Reeb flow. This gives an aperiodic Reeb flow with trapped trajectories on $S\times[0,1]$ for every compact connected oriented surface $S$ of positive genus with nonempty boundary.

\section{Construction of a smooth volume-preserving aperiodic plug}\label{hamproof}

The main tool in the proof of Theorem~\ref{ham} is a novel volume-preserving plug
that traps orbits without creating new closed ones. As mentioned in the Introduction, plugs were introduced
by Wilson~\cite{Wilson} and have played a central role in counterexamples
to the Seifert conjecture in several settings, see e.g.~\cite{Sch,KK,GK,GG}. For background on plugs in dimension three we refer to~\cite{HRP,Rechtman}.

\begin{definition}\label{defn:plug}
    Let $\Sigma$ be a smooth compact surface, possibly with boundary, and consider real numbers $a < b$. A \emph{plug with base $\Sigma$ and $n$ trapped orbits} is a nowhere vanishing vector field $X$ on the manifold $P = \Sigma \times [a, b]$ with the following properties:
    \begin{enumerate}
        \item In an open neighborhood of $\partial P = \left(\partial \Sigma \times [a,b]\right) \cup \left(\Sigma \times \{a,b\}\right)$, we have $X = \partial_y$, where $y$ is the coordinate in $[a,b]$.
        \item At least $n$ orbits are trapped, i.e.,\ there exist distinct points $q_1, \ldots, q_n \in \Sigma$ such that the flow starting at $(q_1, a), \ldots, (q_n, a) \in \Sigma \times \{a\}$ never leaves the plug. 
        \item For any $q \in \Sigma$, if the trajectory starting at \((q,a)\) exits the plug, then it does so at \((q,b)\).
    \end{enumerate}
    We call such a plug a \emph{volume-preserving plug} if there is an area form
    $\omega_\Sigma$ on $\Sigma$ such that $\mathcal{L}_X(\omega_\Sigma\wedge dy)=0$. Such an area form will be called \emph{adapted} to $X$. Moreover, we say that the plug is \emph{aperiodic} if the flow of $X$ has no periodic orbits. 
\end{definition}

\begin{remark}
    If $\omega_\Sigma$ is adapted to the volume-preserving plug field $X$, then $ \omega_P := \iota_X(\omega_\Sigma \wedge dy)$ is a closed two-form on $P = \Sigma \times [a,b]$ of constant rank two whose kernel is spanned by $X$.
\end{remark}

In this section, we construct a smooth volume-preserving aperiodic plug with base the punctured torus $\T^2 \setminus D$, where $D \subseteq \T^2$ is a small disk, trapping at least two orbits. The construction relies on the existence of an aperiodic area-preserving diffeomorphism of the cylinder that is eventually vertical and has a bounded orbit. The existence of this diffeomorphism may be of independent interest.

Let $\T:=\R/\Z$ and consider the annulus $\A:=\T\times\R$ with coordinates $(x, y)$ and symplectic form $dy\wedge dx$, so that $X_K= K_y \partial_x -K_x \partial_y$ is the Hamiltonian vector field associated to the Hamiltonian function $K$ (the subscripts denote partial differentiation). Given a time-dependent Hamiltonian function $K: [0,1] \times \A \to \R$, let us denote the flow of $X_K$ from time $0$ to $s$ by $\Phi_K^s$. For $c\in\R$ and $b\in C^\infty(\T)$ consider the translations
\[
       T_c(x,y):=(x,y+c),\qquad D_b(x,y):=(x,y+b(x)).
\]
Additionally, fix an open arc $J \subseteq \T$ of length less than $3/5$ and consider a nonnegative smooth function $\beta: \T \to \R_{\geq 0}$ supported in $J$ and such that $\int_{\mathbb T} \beta(x)dx=1$.

The following proposition is the key tool that we use to construct the smooth volume-preserving aperiodic plug:

\begin{proposition}\label{cylinder}
For $B > 0$ sufficiently large, there exist $0<c\le1$ and a smooth time-dependent Hamiltonian function
$K:[0,1]\times\A\to\R$, vanishing for $|y|\ge B-2$, such that, for any $\tau > 0$, the symplectic diffeomorphism
\begin{equation}\label{family}
          G:=D_{\tau\beta}\circ T_c\circ\Phi_K^1: \A \longrightarrow \A
\end{equation}
satisfies:
\begin{enumerate}
    \item $G$ has no periodic points.
    \item $G$ has a bounded  orbit contained in $R:=(\T\setminus J)\times[-B,B]$.
\end{enumerate}
\end{proposition}

\begin{remark}
We shall use the freedom to take $\tau$ large to show that $\norm{H-Q}_{C^0}$ in Theorem~\ref{ham} can be made arbitrarily small. We also observe that the bounded orbit in $R$ is independent of $\tau$ because the diffeomorphism $D_{\tau\beta}$ is the identity in $R$.
\end{remark}

For the construction of the plug, we need a point that enters the band $\T\times[-B,B]$
from below and never escapes through the top. The existence of a bounded
orbit gives such a point at every prescribed initial height below $-B$.

\begin{corollary}\label{trapped-orbits-diffeo}
    For any $h < -B$, there exists $x \in \T$ such that $G^k(x, h) \in \T \times (-\infty, B]$ for all $k \geq 1$.
\end{corollary}

\begin{proof}
 Consider the sets of points $C_k$ that remain at height no greater than $B$ after $k$ iterations of $G$, that is, $C_k = G^{-k}(\T \times (-\infty, B])$. Each $C_k$ is connected, since it is the image of the connected set $\T\times(-\infty,B]$ under the diffeomorphism $G^{-k}$. Moreover, each $C_k$ contains the bounded orbit of $G$. Furthermore, $C_{k+1} \subseteq C_k$ since if $(x, y) \in \T \times (B, \infty)$, then $G(x,y) =(x,y+c+\tau \beta(x)) \in \T \times (B, \infty)$, as $y+c+\tau \beta(x) > y > B$. Finally, observe that $C_k \cap (\T \times (-\infty, y)) \neq \emptyset$ for any $y < -B$ since the maximum vertical displacement of $G(x,y)$ is bounded for all $(x,y)\in \mathbb A$.

Set $A_k := C_k \cap (\T \times \{h\})$. Notice that all $A_k \neq \emptyset$ since otherwise we would have a decomposition contradicting the connectedness of $C_k$
    $$
        C_k = [C_k \cap (\T \times (-\infty,h))] \cup [C_k \cap (\T \times (h, \infty))],
    $$
    with the former set being non-empty by the previous argument and the latter being non-empty since it contains the bounded orbit. Therefore, the family $A_k$ is a collection of nested non-empty compact sets and therefore $\cap_k A_k$ is non-empty, as we wanted to prove.

\end{proof}

We postpone the proof of Proposition~\ref{cylinder} to Section~\ref{proof}.
We shall first construct the lower half of the plug. This will give
properties (i) and (ii) of Definition~\ref{defn:plug}, as well as the aperiodicity. To ensure that
every traversing trajectory exits over its entry point, we shall use the standard trick of
gluing the lower half to a reflected copy of itself.

\subsection{Suspension and trapped trajectories}\label{trapping}

For the application below we choose $J$ and $\beta$ with $\beta(0)>0$. Fix $c$ and $K$ as in Proposition~\ref{cylinder} and write $b:=\tau\beta$ for simplicity, so we have the symplectic diffeomorphism
$$
    G:=D_{b}\circ T_c\circ\Phi_K^1: \A \longrightarrow \A.
$$
We are going to suspend $G$ but in such a way that, in the moving coordinates
$(x,y-ct)$, only $\Phi^1_K$ acts during
one time interval, only the vertical displacement $D_b$
acts during another, and the points remain stationary
otherwise.

Split the interval $[0,1]$ into four slots by choosing $0 < T_1 < T_2 < T_3 < 1$. %
Now, let $\sigma: [0,1] \to [0,1]$ be
smooth and nondecreasing, equal to $0$ near $0$ and to $1$ on a neighborhood of $[T_1,1]$. From it, we form the function $L: \T \times \A \to \R$ given by
\[
       L(t,x,y):=\sigma'(t)K(\sigma(t),x,y-ct),
       \qquad \textrm{for }(t,x,y) \in \T \times \A = \T^2 \times \R,
\]
and consider its associated Hamiltonian vector field $Y_L = L_y \partial_x -L_x \partial_y$.

Additionally, let $\kappa: [0,1] \to \R_{\geq 0}$ be a nonnegative smooth function of integral one supported in the interval $(T_2, T_3)$ 
and consider on $\T \times \A$ the vector fields
\begin{equation}\label{suspension}
    Y_0:= \partial_t+ \rho\partial_y, \qquad Y:= Y_0 + Y_L = \partial_t+L_y\partial_x+(\rho-L_x)\partial_y, \qquad \textrm{where } \rho(t,x):=c+b(x)\kappa(t).
\end{equation}
These fields extend periodically and preserve the standard volume form $\mu:=dt\wedge dx\wedge dy$ on $\T^2\times\R$.

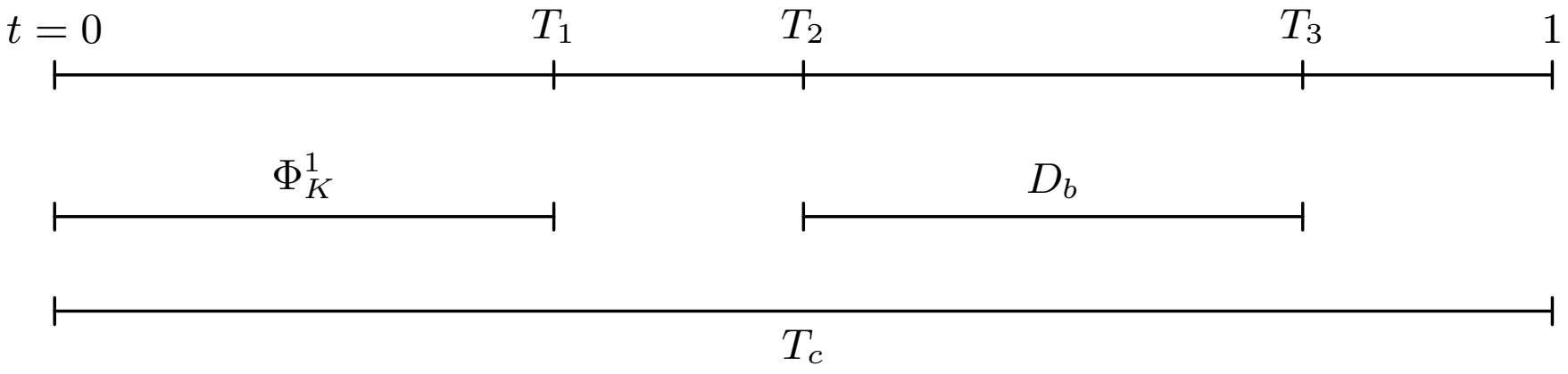
\begin{figure}[htbp]
\centering
\begin{tikzpicture}[proof picture,x=1.85cm,line width=.65pt]

  \draw (0,0) -- (6,0);
  \foreach \x/\lab in {0/{t=0},2/T_1,3/T_2,5/T_3,6/1}{
    \draw (\x,-.10) -- (\x,.10)
      node[above=2pt] {$\lab$};
  }

  \foreach \a/\b/\map in {0/2/{\Phi_K^1},3/5/{D_b}}{
    \draw (\a,-1.05) -- (\b,-1.05)
      node[midway,above=2pt] {$\map$};
    \draw (\a,-1.15) -- (\a,-.95)
          (\b,-1.15) -- (\b,-.95);
  }

  \draw (0,-1.75) -- (6,-1.75)
    node[midway,below=2pt] {$T_c$};

  \draw (0,-1.85) -- (0,-1.65)
        (6,-1.85) -- (6,-1.65);

\end{tikzpicture}
\caption{Suspension of $G$. The vertical drift acts throughout the
period and gives the translation $T_c$ at time one.}
\label{fig:suspension}
\end{figure}

In the coordinates $(x,y-ct)$, the field $Y$ first applies $\Phi_K^1$ during the interval $[0,T_1]$ and then $D_b$ during $[T_2,T_3]$ (see Figure~\ref{fig:suspension}).
Since $D_b$ commutes with $T_c$, the return map of $Y$ to the section $\{0\}\times\A$ is $G$. In particular, $Y$ has no periodic orbits.

Set $H_0:=B+4$ and restrict $Y$ to $\T^2\times[-H_0,H_0]$.
Near the two boundary tori $L$ vanishes, so $Y= Y_0 = \partial_t+ \rho\partial_y$
with $\rho \ge c>0$. In particular, $Y$ is transverse to both tori. Since $Y=\partial_t+c\partial_y$ for $T_3<t<1$, the trajectory
starting at a point $(t,x,-H_0)$ on the lower boundary torus
reaches the Poincar\'e section $t=0$ at height
$h=-H_0+c(1-t)$. Thus, the freedom to prescribe the initial
height $h$ in Corollary~\ref{trapped-orbits-diffeo} translates
into the freedom to prescribe the angular coordinate $t$ of a
trapped point on the lower boundary torus. This way we can obtain as many
trapped orbits as needed.

\begin{proposition}\label{trapped-orbits-plug}
    There exists $T > 0$ such that, for any $t \in [-T, 0]$, there exists $x \in \T$ such that the flow of the point $(t, x, -H_0) \in \T^2\times \{-H_0\}$ under $Y$ is trapped inside $\T^2\times[-H_0,H_0]$.
\end{proposition}

\begin{proof}
    Let $T$ be small enough so that $T_3<1-T < 1$ and $cT<H_0-B$. Given $t \in [-T, 0]$, set $h = -H_0-ct$, so $-H_0\le h\le -H_0+cT<-B$. By Corollary \ref{trapped-orbits-diffeo}, there exists $x \in \T$ such that $(x, h)$ is trapped under $G$. Since $G$ is the return map of $(0, x, h) \in \{0\} \times \A \subseteq \T \times \A$, then the flow of $(0, x, h)$ under $Y$ remains trapped.

    Now, observe that, by the choice of $T$, both $L$ and $\kappa$ vanish for $t\in[-T,0]$, so $Y = \partial_t + c \partial_y$ there. Hence, the flow of $(t, x, -H_0) \in \T^2\times \{-H_0\}$ reaches the point $(0, x, -H_0-ct) = (0, x, h)$, so it also remains trapped, as we wanted to prove.
\end{proof}

\begin{remark}
Proposition~\ref{trapped-orbits-plug} shows that every circle
$\{t\}\times\T\times\{-H_0\}$, with $t\in[-T,0]$, contains
at least one point whose forward trajectory is trapped.
Hence there are uncountably many such points, although
we shall only need two of them. They form a set of zero
measure, since otherwise their trajectories would sweep out
an infinite volume.
\end{remark}

\subsection[Straightening the flow]{Straightening the flow}\label{tube}

The vector field $Y$ defined in the previous section on $\T^2 \times [-H_0, H_0]$ traps orbits but it is not the vertical field $\partial_y$ around the boundaries $\T^2 \times \{-H_0, H_0\}$. Our next goal is to straighten the vector field $Y$ near
the boundary of the thickened torus. By a change of coordinates
and a suitable time reparametrization, we shall obtain a vector
field that preserves a product volume form and coincides with
$\partial_y$ near both boundary tori. We shall then remove
a thin tube of trajectories connecting these tori to obtain
a flow on the product of a punctured torus and an interval,
which is vertical near its entire boundary.

\begin{figure}[htbp]
\centering
\begin{tikzpicture}[proof picture,
    tube/.style={draw=orbitink,line width=.75pt,fill=cyan!12},
    flow/.style={line width=.85pt,marked path=.72},
    point/.style={circle,fill=black,inner sep=0pt,minimum size=3pt}]

  \foreach \a in {0,8.65}{
    \begin{scope}[xshift=\a cm]
      \foreach \h/\lab/\sty in {0/{-H_0}/solid,2.2/y/guide,4.4/H_0/solid}{
        \draw[\sty] (0,\h-.47) -- (5.4,\h-.47) -- (6.4,\h+.47)
                    -- (1,\h+.47) -- cycle;
        \node[left] at (.28,\h) {$\lab$};
      }
    \end{scope}
  }

  \draw[tube] (.91,0) -- (.91,4.4)
    arc (180:360:.59 and .19) -- (2.09,0)
    arc (0:-180:.59 and .19) -- cycle;

  \draw[tube] (1.50,4.4) ellipse (.59 and .19);

  \draw[flow] (4.12,0) -- (4.12,4.4)
    node[pos=.72,right=3pt] {$\partial_y$};

  \node[point] at (4.12,2.2) {};
  \node[left=2pt] at (4.12,2.2) {$(s,x,y)$};
  \node[point] at (4.12,4.4) {};

  \draw[->,line width=.7pt] (6.55,2.2) -- (7.95,2.2)
    node[midway,above=2pt] {$\Psi_+$};

  \begin{scope}[xshift=8.65cm]

    \draw[tube]
      (.91,0) .. controls (1.09,1.15) and (2.31,1.38) .. (2.45,4.4)
      arc (180:360:.59 and .19)
      .. controls (3.49,1.38) and (2.27,1.15) .. (2.09,0)
      arc (0:-180:.59 and .19) -- cycle;

    \draw[tube] (3.04,4.4) ellipse (.59 and .19);
    \node[orbitink] at (2.50,2.2) {$T$};

    \draw[flow] (4.12,0)
      .. controls (4.24,.97) and (4.78,1.19) .. (4.94,2.2)
      .. controls (5.05,2.92) and (5.06,3.54) .. (5.10,4.4)
      node[pos=.42,right=3pt] {$Z_0$};

    \node[point] at (4.94,2.2) {};
    \node[left=2pt] at (4.94,2.2) {$(t,x,y)$};
    \node[point] at (5.10,4.4) {};

  \end{scope}

  \foreach \a in {0,8.65}{
    \begin{scope}[xshift=\a cm]

      \draw (0,3.93) -- (5.4,3.93);

      \draw[orbitink,dashed] (.91,0) arc (180:0:.59 and .19);
      \node at (1.50,0) {$D$};

      \node[point] at (4.12,0) {};
      \node[left=2pt] at (4.12,0) {$(s,x,-H_0)$};

    \end{scope}
  }

\end{tikzpicture}
\caption{The map $\Psi_+$ sends each vertical segment to the trajectory
of $Z_0$ with the same entry point, preserving the height $y$.
Here $t=t(s,x,y)$ and the blue tube is
$T=\Psi_+(D\times[-H_0,H_0])$.}
\label{fig:straightening}
\end{figure}
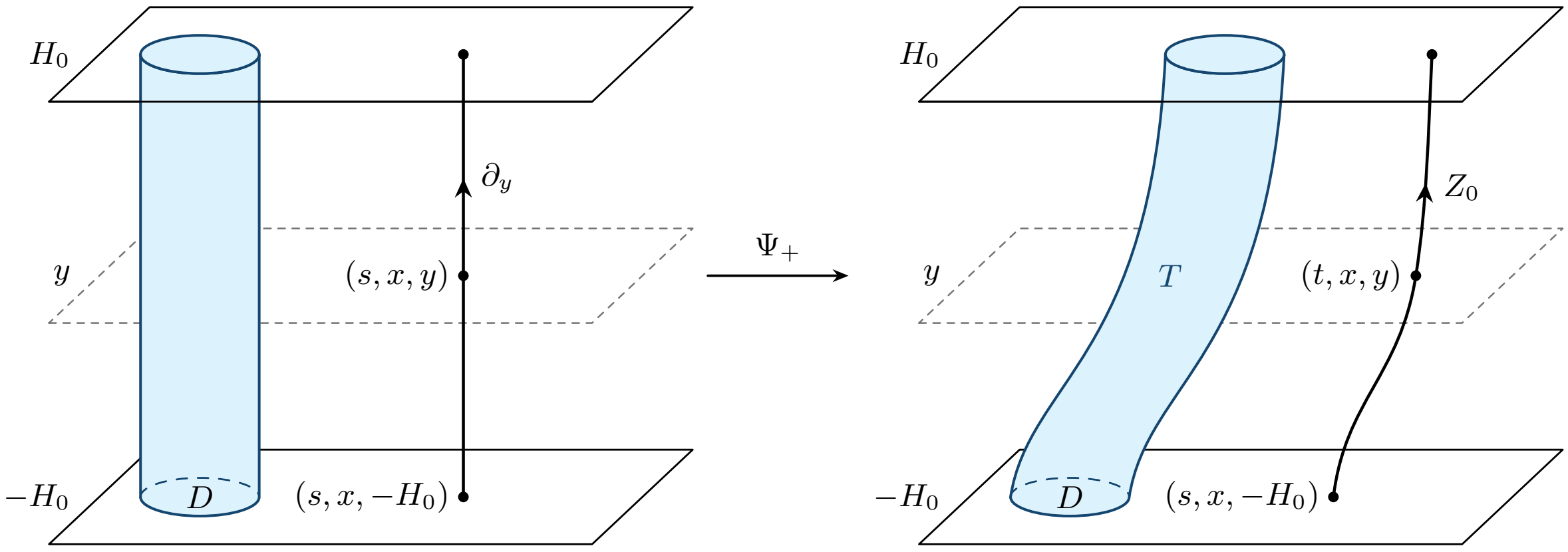

To this end, notice that $\rho(t,x) = c +b(x) \kappa(t) \geq c > 0$, so we can consider the vector fields on $\T^2 \times [-H_0, H_0]$ given by
$$
    Z_0 := \rho^{-1}Y_0 = \rho^{-1} \partial_t+\partial_y, \qquad Z := \rho^{-1}Y = Z_0 + \rho^{-1}Y_L.
$$
If we denote by $\psi_{Z_0}^r:\T^2\times\R\to\T^2\times\R$ the flow of $Z_0$ at time $r$, we obtain a diffeomorphism, as depicted in Figure \ref{fig:straightening}
\[
    \Psi_+:\T^2\times[-H_0,H_0]
    \longrightarrow \T^2\times[-H_0,H_0],
    \qquad
    \Psi_+(s,x,y)
    :=\psi_{Z_0}^{y+H_0}(s,x,-H_0).
\]
Notice that, by the form of $Z_0$, the coordinate $x$ remains constant along its trajectories and $y$ increases at unit speed. Hence,
\[
    \Psi_+(s,x,y)=(t(s,x,y),x,y)
\]
for some smooth function $t:\T^2\times[-H_0,H_0]\to\T$. By construction, $\Psi_+^*Z_0=\partial_y$. In particular, since $Y=Y_0$ near the boundary, we have
\[
    \Psi_+^*Z = \Psi_+^*(\rho^{-1}Y)=\partial_y
\]
in a neighborhood of $\T^2\times\{-H_0,H_0\}$.

Regarding the volume forms, notice that, for $\mu=dt\wedge dx\wedge dy$ on $\T^2\times[-H_0,H_0]$ as above, we have
\begin{equation}\label{eq:comparison-forms}
    \iota_Y\mu=(\rho\,dt-dy)\wedge dx-dt\wedge dL
    =\iota_{Y_0}\mu-dt\wedge dL.
\end{equation}

Since $Y_0$ preserves $\mu$, the vector field $Z_0=\rho^{-1}Y_0$ preserves the volume form $\rho\mu$. Consider on the entry torus $\T^2$ with coordinates $(s,x)$, the area form
\[
    \omega_{\Sigma}:=\rho(s,x)\,ds\wedge dx.
\]
A direct calculation shows that
\begin{equation}\label{eq:volume-straightening}
    \Psi_+^*(\rho\mu)=\omega_\Sigma \wedge dy.
\end{equation}
In particular, we get $\Psi_+^*(\iota_{Y_0}\mu)
    =\Psi_+^*\big(\iota_{Z_0}(\rho\mu)\big)
    =\iota_{\partial_y}(\omega_{\Sigma}\wedge dy)
    =\omega_\Sigma$. Therefore, pulling back~\eqref{eq:comparison-forms} by $\Psi_+$, we obtain
\begin{equation}\label{eq:comparison-forms-omega}
    \Psi_+^*(\iota_Y\mu)
    =\omega_\Sigma-\Psi_+^*(dt\wedge dL)
    =\omega_\Sigma+d\big(\Psi_+^*(L\,dt)\big).
\end{equation}

Finally, let us remove a small tube from $\T^2 \times [-H_0, H_0]$. For this purpose, choose a small open disk $D \subseteq \T^2$ centered at $(t, 0)$ with $T_1 <t < T_2$ and such that $\beta(x) > 0$ for $(t, x) \in \overline{D}$. If we choose the parameter $\tau$ in Proposition \ref{cylinder} big enough so that $\tau\beta(x) > 2H_0$ on $D$, then we can guarantee that the flow of a point $(t, x, -H_0) \in D \times \{-H_0\}$ under $Z_0$ is made of points of the form $(t', x, y)$ with $t'<T_3$, so $Y = Y_0$ on a neighborhood of the flow of $D$.

In particular, let $T$ be the tube swept out by the trajectories of $Z_0$
starting at $D\times\{-H_0\}$ and ending at the upper
boundary torus, that is,
\[
    T:=\Psi_+(D\times[-H_0,H_0]).
\] 
Then $\Psi_+$ restricts to a diffeomorphism
\begin{equation}\label{eq:psi+}
    \Psi_+: \Sigma \times [-H_0, H_0] \longrightarrow \left(\T^2 \times [-H_0, H_0]\right) \setminus T,
\end{equation}
where $\Sigma = \T^2 \setminus D$, see Figure~\ref{fig:straightening}. Moreover, the lateral wall of the tube is invariant under $Y$, since $Y=Y_0$ there.

Finally, since $L$ vanishes on a neighborhood of both the horizontal boundary tori and the lateral wall of the tube, it follows from~\eqref{eq:comparison-forms-omega} that,
in a neighborhood of $\partial(\Sigma\times[-H_0,H_0])$, we have
\begin{equation}\label{eq:boundary-omega}
    \Psi_+^*(\iota_Y\mu)=\omega_\Sigma.
\end{equation}
Furthermore, in the same neighborhood,
\begin{equation}\label{eq:boundary-X}
    \Psi_+^*Z
    =\Psi_+^*Z_0=\partial_y.
\end{equation}

\subsection{Wilson's reflection construction}\label{mirror}

By the previous construction, the vector field $X_+ := \Psi_+^*Z$ on $\Sigma \times [-H_0, H_0]$ is an aperiodic trap satisfying properties (i) and (ii) of Definition \ref{defn:plug}. However, (iii) may not be fulfilled since a non-trapped point $(q, -H_0)$ may exit the plug at $(q', H_0)$ with $q' \neq q$.

\begin{figure}[htbp]
\centering
\begin{tikzpicture}[proof picture, x=1.3cm, y=1.2cm,
  trajectory/.style={line width=.85pt,marked path=.5}]
  \definecolor{trapped}{RGB}{168,38,48}

  \foreach \h/\lab in {0/{-H_0},2/{H_0},4/{3H_0}}{
    \draw (0,\h-.4) -- (5,\h-.4) -- (6,\h+.4)
          -- (1,\h+.4) -- cycle;
    \node[left] at (.3,\h) {$\lab$};
  }

  \draw[guide] (4.5,0) -- (4.5,4);

  \draw[trajectory]
    (4.5,0) -- (4.5,.32)
    .. controls (4.5,1.1) and (3.2,.9) .. (3.2,1.68)
    -- (3.2,2);

  \draw[trajectory]
    (3.2,2) -- (3.2,2.32)
    .. controls (3.2,3.1) and (4.5,2.9) .. (4.5,3.68)
    -- (4.5,4);

  \foreach \h in {0,4}
    \fill (4.5,\h) circle (1.5pt) node[left=2pt] {$q$};

  \fill (3.2,2) circle (1.5pt) node[right=2pt] {$q'$};

  \node at (5.1,1) {$X_+$};
  \node at (5.1,3) {$X_-$};

  \begin{scope}[color=trapped]
    \fill (2.35,0) circle (1.5pt);

    \draw[line width=.85pt,marked path=.28]
      (2.35,0) -- (2.35,.25)
      .. controls (2.35,.83) and (.85,.51) .. (.85,1.07)
      .. controls (.85,1.55) and (2.58,1.49) .. (2.58,1.06);

    \draw[densely dotted,line width=.85pt]
      (2.58,1.06)
      .. controls (2.58,.81) and (1.5,.91) .. (1.5,1.16);
  \end{scope}

\end{tikzpicture}
\caption{Wilson's reflection construction. The trajectory entering
at $q$ passes through $q'$ and retraces its path in the reflected
copy. A trapped trajectory never reaches the common face.}
\label{fig:reflection}
\end{figure}
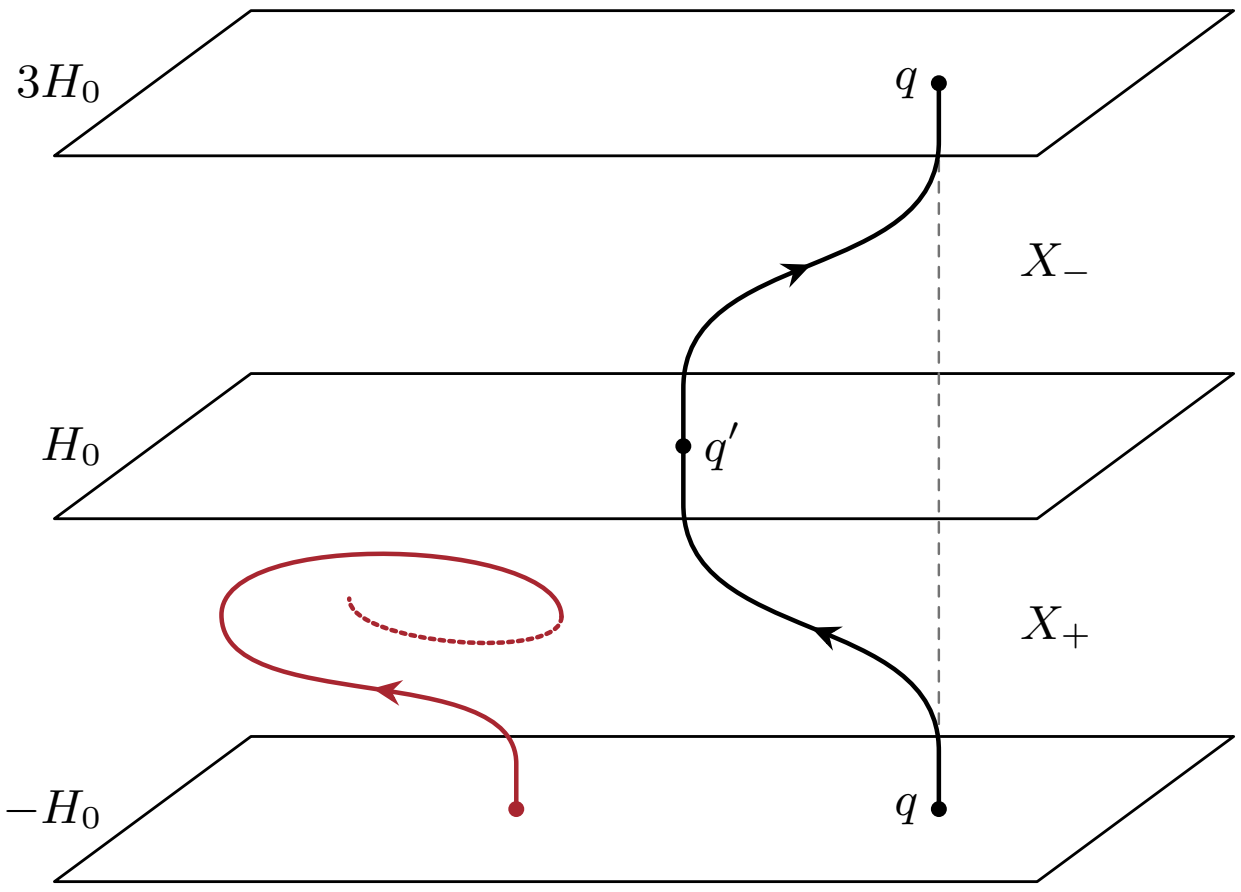

To solve this issue, we shall use Wilson's reflection construction~\cite{Wilson,GK}, as depicted in Figure \ref{fig:reflection}. This corresponds to considering the double plug
\[
    P:=\Sigma\times[-H_0,3H_0]
\]
obtained by gluing $\Sigma\times[-H_0,H_0]$, endowed with the forward flow, to
$\Sigma\times[H_0,3H_0]$, endowed with the reflected backward flow.
More explicitly, let $P_0:=\big(\T^2\times[-H_0,H_0]\big)\setminus T$ be the original drilled fat torus. In addition to the diffeomorphism
\[
    \Psi_+:\Sigma\times[-H_0,H_0]\longrightarrow P_0
\]
constructed in the previous section, consider the diffeomorphism
\[
    \Psi_-:\Sigma\times[H_0,3H_0]\longrightarrow P_0,
    \qquad
    \Psi_-(s,x,y):=\Psi_+(s,x,2H_0-y).
\]
Since $X_+ = \Psi_+^*Z=\partial_y$ near the boundary of the first half, we have
\[
    \Psi_-^*Z=-\partial_y
\]
near the boundary of the second half. Consequently, the vector fields $X_+ =\Psi_+^*Z$ and $X_- := -\Psi_-^*Z$ agree with $\partial_y$ near the common face and hence glue smoothly to define a vector field, which we will denote by $X$, on $P$ as well as a diffeomorphism
$$
    \Psi: \Sigma \times [-H_0, 3H_0] \to P_0 \cup_{\T^2-D}P_0.
$$

Moreover, since the reflection preserves the coordinates $(s,x)$ and reverses the vertical coordinate, it follows from~\eqref{eq:volume-straightening} that
\begin{equation}\label{eq:volume-reflection}
    \Psi_\pm^*(\rho\mu)=\pm\omega_\Sigma \wedge dy.
\end{equation}

\begin{proposition}\label{theplug}
The vector field $X$ on
$P=\Sigma\times[-H_0,3H_0]$ is a volume-preserving aperiodic plug with at least
two trapped orbits, with adapted area form
$\omega_\Sigma$.
\end{proposition}

\begin{proof}
Properties~(i) and (ii) follow directly from the construction of the two halves of the plug. Moreover, since $X=\partial_y$ near the common face, no trajectory can cross it twice.
Thus any periodic orbit would have to be contained in one of the two halves, contradicting the aperiodicity of $Y$.
Additionally, Wilson's reflection construction addresses property~(iii), since a trajectory entering at $(q,-H_0)$ and reaching the common face at $(q',H_0)$ retraces its path in the reflected copy and exits at $(q,3H_0)$, see Figure~\ref{fig:reflection}. 

Finally, to see that $X$ preserves the volume form
$\Omega_P :=\omega_\Sigma\wedge dy$, notice that,
by~\eqref{eq:volume-reflection}, on each half
we have
\begin{equation}\label{eq:plug-form}
    \iota_X\Omega_P
    =\iota_{X_{\pm}}
        \big(\pm\Psi_\pm^*(\rho\mu)\big)
    =\Psi_\pm^*(\iota_Y\mu).
\end{equation}
Since $Y$ preserves $\mu$, it follows that
$d(\iota_X\Omega_P)=0$ and thus,
$\mathcal L_X\Omega_P=0$ by Cartan's formula, finishing the proof.
\end{proof}

\section[Embedding the plug and proof of Theorem A]{Embedding the plug and proof of Theorem~\ref{ham}}\label{embed}

In this section we prove Theorem~\ref{ham} using the plug
constructed in Section~\ref{hamproof}. The main difficulty
is to embed the plug in the standard symplectic $\R^4$ so
that its trajectories become the characteristics of the
resulting hypersurface. To appreciate the subtlety of this
step, recall that Ginzburg and G\"urel~\cite[p.~955]{GG}
explicitly pointed out that their embedding argument did
not apply to the volume-preserving plug constructed by
G.~Kuperberg. What makes the embedding possible in our case
is that the Hamiltonian perturbation generated by $L$ is
confined to a region where the unperturbed flow is a
translation. This allows us to realize the prescribed
dynamics by a simultaneous change of the angular and energy
coordinates. Put $E_0:=\alpha/2$, where $\alpha$ is the
irrational number in Theorem~\ref{ham}. Recall that we were working with the Hamiltonian function
$$
    Q: \R^4 = \C^2 \longrightarrow \R, \qquad Q(w_1, w_2)=\frac{1}{2}\big(|w_1|^2+\alpha|w_2|^2\big).
$$
The only closed characteristics
of the ellipsoid 
$$M_0=Q^{-1}(E_0)$$ 
are the two coordinate circles.

We recall that $X$ denotes the volume-preserving vector field on $P=\Sigma\times[-H_0,3H_0]$ obtained by Wilson's reflection
construction in Section~\ref{mirror}. We want to deform a small portion of $M_0$ so that the restriction of
$\std = dx_1 \wedge dy_1 + dx_2 \wedge dy_2$ to the deformed portion
pulls back to a positive constant multiple of the two-form
\begin{equation}\label{plugform}
    \omega_P:=\iota_X\Omega_P,\qquad \Omega_P=\omega_\Sigma\wedge dy.
\end{equation}
Its kernel will then give precisely the trajectories of the plug.
By~\eqref{eq:plug-form} and~\eqref{eq:comparison-forms-omega}, this form is explicitly given by
\begin{equation}\label{eq:omega-P}
    \omega_P=\Psi^*(\iota_Y\mu)
    =\omega_\Sigma+ \Psi^*\left(dL \wedge dt\right).
\end{equation}
Here and below we use the same notation for $\omega_\Sigma$ and its
pullback by the projection onto $\Sigma$.

In Section~\ref{transverse} we place the base of the plug transverse
to the flow of the Hamiltonian vector field associated to $Q$, with a trapped entry on each coordinate circle.
In Section~\ref{box} we introduce symplectic coordinates in a neighborhood
of the resulting flow box. Using these coordinates, by changing an angle as well as the energy, we can realize the desired two-form with an arbitrarily small change
in energy. Finally, in Section~\ref{completion} we construct the
Hamiltonian and use the entry-exit condition of the plug to rule out closed
characteristics on the deformed ellipsoid.

\subsection[Placing the plug]{Placing the plug}\label{transverse}

We can intercept the two coordinate circles in a single flow box. For this purpose, choose $R_*>1$ sufficiently close to one so that $|3-2\alpha|R_*^3<2\alpha$ (the reason for this choice will become evident later) and consider the compact surface
\[
    C:=\{(u,v)\in\C^2:u^3+v^2=1,\ |u|\leq R_*\}.
\]
Projection onto the first coordinate gives a connected
double cover of a disk with three simple branch points,
namely the three cube roots of unity, showing that the Euler
characteristic is 
$$\chi(C) =2-3=-1.$$ 
Additionally, the boundary of $C$ is connected,
since a circuit around the three branch points interchanges the two sheets, which implies that $C$ is diffeomorphic to a punctured torus.

Given $(u,v) \in C$, let $r_{uv}$ be the unique positive solution to the equation $r^4_{uv}|u|^2+r^6_{uv}|v|^2=1$. It allows us to form the embedding
$$
    i: C \longrightarrow M_0, \qquad i(u,v) = \left(\sqrt\alpha\,r^2_{uv}u,r^3_{uv}v\right)
$$
and denote by $S := i(C) \subseteq M_0$ its image. Notice that both periodic orbits meet the interior of $S$, since $(1,0)$ and $(0,1)$ are mapped to $p_1=(\sqrt\alpha,0)$ and $p_2=(0,1)$, respectively.

\begin{remark}
    The periodic orbits actually intersect $S$ more than once. For instance, the orbit through $p_1$ meets $S$ at two other points, whereas the orbit through $p_2$ also intersects $S$ at another point. However, this will be no problem, since trapping the orbits at $p_1$ and $p_2$ will be enough to destroy the periodic cycles.
\end{remark}

Now, let us define $f: \C^2 \to \R$ by
$$
    f(w_1, w_2) = \textup{Im}\left[ \left(\frac{w_1}{\sqrt\alpha}\right)^3+w_2^2\right].
$$
A direct calculation shows that $S \subseteq M_0 \cap f^{-1}(0)$. This implies that the Hamiltonian vector field $X_Q$ associated to $Q: \R^4 \to \R$ is transverse to $S$, since
\begin{align*}
    df(X_Q)
    &=r_{uv}^6\operatorname{Re}(3u^3+2\alpha v^2) =r_{uv}^6\big(2\alpha+(3-2\alpha)
        \operatorname{Re}(u^3)\big)>0,
\end{align*}
where the last inequality follows from the choice
of $R_*$. Thus $S$, and even a slight enlargement
of it, is transverse to $X_Q$.

Now, consider the plug $P = \Sigma \times [-H_0, 3H_0]$ of Section \ref{hamproof}, with its adapted form $\omega_\Sigma = \rho(s, x) \, ds \wedge dx$. Let $q_1, q_2 \in \Sigma$ be two trapped entry points. The following lemma allows us to identify the base $\Sigma$ of the plug with $S$, matching their area forms up to a constant factor and placing a trapped entry point on each periodic orbit.

\begin{lemma}\label{lem:embedding-surface}
    There is a diffeomorphism $j:\Sigma\to S$ such that $j(q_1) = p_1$, $j(q_2) = p_2$ and
\begin{equation}\label{measure}
    j^*\std=a\,\omega_\Sigma,\qquad
    \textup{where } a:=\frac{1}{C+\tau}\int_S\std,
\end{equation}
for a certain constant $C$ independent of $\tau$.
\end{lemma}

\begin{proof}
Recall from Sections~\ref{trapping} and~\ref{tube} that $\rho(s, x) = c + \tau \beta(x) \kappa(s)$ with $\beta$ and $\kappa$ of integral $1$ on $\T$ and $\kappa = 0$ on $D$. Thus, we have
$$
    \int_\Sigma \omega_\Sigma = \int_{\T^2} \omega_\Sigma - \int_D \omega_\Sigma =  c + \tau - c|D|,
$$
where $|D| = \int_D ds \wedge dx$ is the standard area of $D$.

Now, choose any orientation-preserving diffeomorphism $j_0: \Sigma \to S$. The previous calculation implies that, taking $C = c(1 - |D|)$, we have that the forms $\omega_1 := a \omega_\Sigma$ and $\omega_2 = j_0^*\std$ have equal area on $\Sigma$. By Banyaga's version of Moser's theorem for manifolds with boundary~\cite{Banyaga}, we obtain a diffeomorphism $\varphi: \Sigma \to \Sigma$ such that $\varphi^* \omega_2 = \omega_1$. In this manner, $j_1 = j_0 \circ \varphi: \Sigma \to S$ satisfies $j_1^* \std = \omega_1 = a \omega_\Sigma$.

To arrange the trapped points, let $q_1' = j_1^{-1}(p_1)$ and $q_2' = j_1^{-1}(p_2)$. By the two-transitivity of the group of compactly supported area-preserving diffeomorphisms of $\operatorname{int}\Sigma$ \cite[Theorem, part~(3)]{MV}, there exists a diffeomorphism $\psi:\Sigma\to\Sigma$ preserving $\omega_\Sigma$ such that $\psi(q_1)=q_1'$ and $\psi(q_2)=q_2'$. Therefore, $j = j_1 \circ \psi: \Sigma \to S$ is the desired diffeomorphism. 
\end{proof}

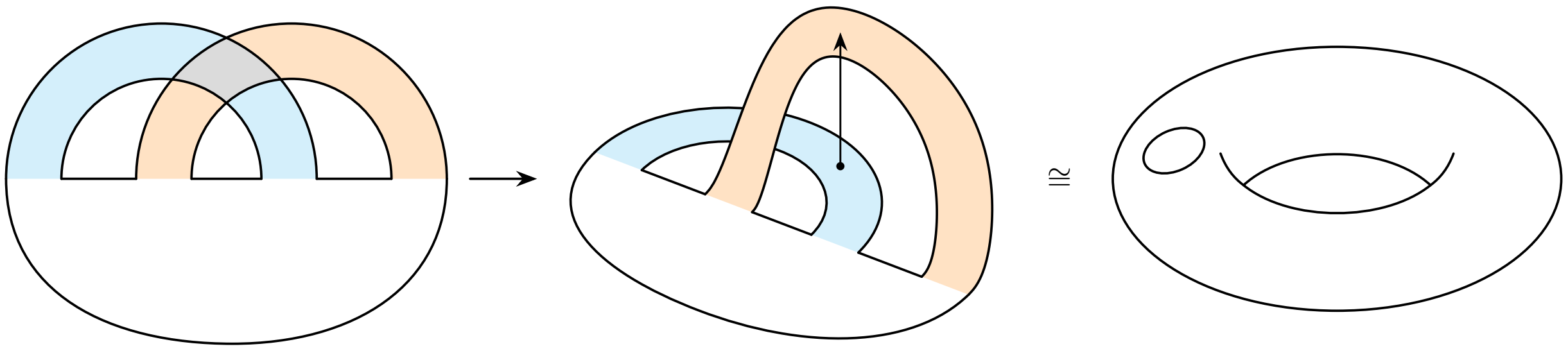
\begin{figure}[htbp]
\centering
\begin{tikzpicture}[line width=.7pt,line cap=round,line join=round,
    font=\footnotesize,inner sep=1.5pt,>=Stealth,
    blueband/.style={fill=cyan!15!white},
    ochreband/.style={fill=orange!23!white}]

  \begin{scope}[shift={(0,0)}]
    \draw (-2.27,0)
      .. controls (-2.27,-1.19) and (-1.20,-1.70) .. (.06,-1.70)
      .. controls (1.32,-1.70) and (2.27,-1.10) .. (2.27,0);

    \draw (-1.70,0) -- (-.93,0)
          (-.36,0) -- (.36,0)
          (.93,0) -- (1.70,0);

    \path[blueband] (-2.27,0) arc (180:0:1.60)
      -- (.36,0) arc (0:180:1.03) -- cycle;

    \path[ochreband] (-.93,0) arc (180:0:1.60)
      -- (1.70,0) arc (0:180:1.03) -- cycle;

    \begin{scope}
      \clip (-2.27,0) arc (180:0:1.60)
        -- (.36,0) arc (0:180:1.03) -- cycle;
      \fill[black!14] (-.93,0) arc (180:0:1.60)
        -- (1.70,0) arc (0:180:1.03) -- cycle;
    \end{scope}

    \draw (-.93,0) arc (180:0:1.60)
          (-.36,0) arc (180:0:1.03);
    \draw (-2.27,0) arc (180:0:1.60)
          (-1.70,0) arc (180:0:1.03);
  \end{scope}

  \draw[->] (2.51,0) -- (3.20,0);

  \begin{scope}[shift={(5.72,-.46)}]
    \begin{scope}[yscale=.61,rotate=-32]
      \draw (-2.27,0)
        .. controls (-2.27,-1.19) and (-1.20,-1.70) .. (.06,-1.70)
        .. controls (1.32,-1.70) and (2.27,-1.10) .. (2.27,0);

      \draw (-1.70,0) -- (-.93,0)
            (-.36,0) -- (.36,0)
            (.93,0) -- (1.70,0);

      \path[blueband] (-2.27,0) arc (180:0:1.60)
        -- (.36,0) arc (0:180:1.03) -- cycle;

      \draw (-2.27,0) arc (180:0:1.60)
            (-1.70,0) arc (180:0:1.03);

      \coordinate (Pone) at (-1.14,-.67);
      \coordinate (Ptwo) at (1.14,-.67);
      \coordinate (crossing) at (0,1.14);
    \end{scope}

    \def\rimplot#1#2#3{#3 plot[domain=#1]
      ({.67*cos(32)+#2*cos(\u-32)},
       {.61*(#2*sin(\u-32)-.67*sin(32))
         +(1.46+.29*(#2-1.315))*(1-exp(-4*sin(\u)^2))
         *sin(\u)^.4*exp(.55*(\u*pi/180-2))})}

    \begin{scope}[variable=\u,samples=61,smooth]
      \path[ochreband] \rimplot{180:0}{1.60}{}
          \rimplot{0:180}{1.03}{--} -- cycle;
      \foreach \r in {1.60,1.03}
        \draw \rimplot{0:180}{\r}{};
    \end{scope}

    \fill (crossing) circle (1.2pt);
    \draw[->,line width=.55pt] (crossing) -- ++(0,1.38)
      node[pos=.45,right=0pt] {};
  \end{scope}

  \node at (8.58,0) {$\cong$};

  \begin{scope}[shift={(11.44,0)}]
    \draw (0,0) ellipse (2.31 and 1.36);

    \draw (-.963,-.066)
      .. controls (-.50,.36) and (.50,.36) .. (.963,-.066)
      .. controls (.485,-.45) and (-.485,-.45) .. cycle;

    \draw (-1.20,.26)
      .. controls (-1.145,.11) and (-1.063,.008) .. (-.963,-.066)
          (1.20,.26)
      .. controls (1.145,.11) and (1.063,.008) .. (.963,-.066);

    \draw (-1.68,.29) ellipse [x radius=.33,y radius=.21,rotate=24];

  \end{scope}

\end{tikzpicture}
\caption{Kuperberg's bridge immersion. The two bands cross in the transverse disk. Lifting one along the flow gives an embedded punctured torus transverse
to the flow.}
\label{fig:bridge}
\end{figure}

\begin{remark}
    In this work, since the original flow is very explicit, we decided to place the plug using the concrete embedding $i: C \to S \subseteq M_0$. In general, an alternative embedding can be obtained by using the so-called Kuperberg's bridge immersion~\cite[Fig.~3]{GK}. This construction allows us to embed a punctured torus transverse to the flow, as in Figure \ref{fig:bridge}. Roughly speaking, it operates by choosing a disk transverse to the flow, and then considering a smaller disk inside it with two handles attached. These two handles intersect, but then we can separate them by letting one of them move slightly upwards with the flow, creating a ``bridge''. This provides a transverse embedding of a disk with two handles, which is diffeomorphic to the punctured torus that we use as the base of the plug. 
\end{remark}

\subsection{Symplectic realization of the plug}\label{box} 

Consider now the flow $\Phi_Q^r: M_0 \to M_0$ of the Hamiltonian vector field $X_Q$ associated to $Q$. By the global Hamiltonian flow-box theorem \cite[Appendix D, Lemma 41]{Marco}, applied to a slight radial thickening of $S$, there exist $\epsilon,v_0>0$ and an embedding
\[
    \mathcal{F}_0:
    S\times(-\epsilon,\epsilon)
    \times(-v_0,v_0)\longrightarrow\R^4
\]
satisfying $\mathcal{F}_0(p,r,0)=\Phi_Q^r(p)$ and $Q\circ \mathcal{F}_0 = E_0-v$, as well as
\[
    \mathcal{F}_0^*\std=\std|_S +dr\wedge dv.
\]

In particular, for $\delta>0$ small, we pull it back to obtain an embedding
$$
    \mathcal{F}: \Sigma \times [-H_0, 3H_0] \times (-v_0,v_0)\longrightarrow\R^4, \qquad \mathcal{F}(q, y, v) = \mathcal{F}_0(j(q), \delta(y+H_0), v).
$$
This embedding satisfies $Q\circ \mathcal{F}=E_0-v$ and
$$
    \mathcal{F}^*\std=a\omega_\Sigma+ \delta \,dy\wedge dv.
$$

\begin{remark}
The parameter $\delta$ used in the definition of $\mathcal{F}$ depends only on the surface $S \subseteq M_0$. In particular, it remains constant when we vary the parameter $\tau$ of the plug.
\end{remark}

In order to realize the plug $P$ symplectically, recall that the trajectories of the plug are the integral
curves of the kernel of the closed two-form~\eqref{eq:omega-P}, given by
$$
    \omega_P = \iota_X(\omega_\Sigma \wedge dy) = \omega_\Sigma-\Psi_\pm^*(dt\wedge dL).
$$

To do so, we perturb the embedding $\mathcal{F}: \Sigma \times [-H_0, 3H_0] \times (-v_0,v_0)\to \R^4$. For this purpose, introduce the map $A: \T^2 \times \R \to \T^2 \times \R$ by
$$
A(t,x,y) =\left(t,x-\frac{L(t,x,y)}{c},y\right).
$$
Since $L$ vanishes in the removed tube, this map is well-defined on $P_0 = \big(\T^2\times[-H_0,H_0]\big)\setminus T$ and agrees with the identity near the boundary. Recall from Section~\ref{trapping} that
$L(t,x,y)=\sigma'(t)K(\sigma(t),x,y-ct)$ and from
Section~\ref{mirror} that the diffeomorphisms $\Psi_+$
and $\Psi_-$ identify the lower and upper halves of the
plug $P$, respectively, with $P_0$. Using these identifications,
we define on each half of $P$
\[
    \mathcal{A}:=\Psi_\pm^{-1}\circ A\circ\Psi_\pm,\qquad
    \mathcal{L}:=\mp L\circ\Psi_\pm.
\]
With these notions at hand, we define the deformed embedding by
$$
\Theta: P = \Sigma \times [-H_0, 3H_0] \to \R^4, \qquad \Theta(s,x,y)
=
\mathcal{F}\left(\mathcal{A}(s,x,y), \frac{a}{\delta c} \mathcal{L}(s,x,y)
\right),
$$
where we recall that $a = (C+\tau)^{-1}\int_S\std$. It is easy to check that $\Theta$ is indeed an embedding (even though $\mathcal{A}$ need not be a diffeomorphism).

The following proposition shows that the embedding $\Theta$ realizes the dynamics of the plug.

\begin{proposition}\label{prop:deformed-embedding}
The map $\Theta:P\to\R^4$ satisfies
\[
    \Theta^*\std=a\,\omega_P.
\]
In particular, the characteristic line field of the deformed hypersurface pulls back to the line field spanned by $X$.
\end{proposition}

\begin{proof}
Since $\rho(t,x)=c$ on the strip $\mathcal S := (0,T_1)\times\T\times(-H_0,H_0) \subseteq P_0$ containing the support of $L$, it follows from~\eqref{eq:comparison-forms} that
on $\mathcal S$ we have
\begin{align*}
    A^*(\iota_{Y_0}\mu) = (c\,dt-dy)\wedge d\left(x-\frac{L}{c}\right) =\iota_{Y_0}\mu-dt\wedge dL+\frac{1}{c}\,dy\wedge dL =\iota_Y\mu+\frac{1}{c}\,dy\wedge dL.
\end{align*}
Furthermore, this identity holds on all of $P_0$ since, outside $\mathcal S$, the transformation $A$ is the identity and $L$ vanishes.

On each half of the plug, $\Psi_\pm^*dy=\pm dy$ and
$\Psi_\pm^*dL=\mp d\mathcal{L}$ by the definition of $\mathcal{L}$.
Thus $\Psi_\pm^*(dy\wedge dL)=-dy\wedge d\mathcal{L}$ on both halves.
Using $\Psi_\pm^*(\iota_{Y_0}\mu)=\omega_\Sigma$ and
\eqref{eq:plug-form}, we obtain
\begin{align*}
    \mathcal{A}^*\omega_\Sigma =\Psi_\pm^*\big(A^*(\iota_{Y_0}\mu)\big) =\omega_P-\frac{1}{c}\,dy\wedge d\mathcal{L}.
\end{align*}
Finally, since $\mathcal{A}$ preserves $y$ and
$\mathcal{F}^*\std=a\omega_\Sigma+\delta\,dy\wedge dv$, we have
\begin{align*}
    \Theta^*\std =a\,\mathcal{A}^*\omega_\Sigma
      +\delta\,dy\wedge d\left(\frac{a}{\delta c}\mathcal{L}\right) =a\,\omega_P-\frac{a}{c}\,dy\wedge d\mathcal{L}
      +\frac{a}{c}\,dy\wedge d\mathcal{L} =a\,\omega_P.
\end{align*}
Moreover, since $\Theta$ is an embedding and $a>0$, this identity
implies that $d\Theta$ maps $\ker\omega_P=\langle X\rangle$
onto $\ker(\std|_{\Theta(P)})$, which is precisely the
characteristic line field of the deformed hypersurface.
\end{proof}

\subsection{Proof of Theorem~\ref{ham}}\label{completion}

We are now ready to complete the proof of Theorem~\ref{ham}. Our goal is to realize the ellipsoid obtained by inserting the
plug as a regular energy level of a Hamiltonian arbitrarily
$C^0$-close to $Q$. To this end, we shall extend the deformation
of the flow box to an ambient isotopy supported in a thin
neighborhood of $M_0$ and use it to transport the Hamiltonian $Q$. Let us first deform the original flow box into the embedded plug by an
isotopy. To do so, for $\lambda\in[0,1]$, set
\[
    A_\lambda(t,x,y):=\left(t,x-\frac{\lambda L(t,x,y)}{c},y\right),
    \qquad
    \mathcal{A}_\lambda:=\Psi_\pm^{-1}\circ A_\lambda\circ\Psi_\pm
\]
on the corresponding halves of the plug. In this manner, we get a smooth isotopy of embeddings
\[
    \Theta_\lambda:P\longrightarrow\R^4,\qquad
    \Theta_\lambda(z):=
    \mathcal{F}\left(\mathcal{A}_\lambda(z),\frac{\lambda a}{\delta c}\mathcal{L}(z)\right),
\]
with $\Theta_0(z)=\mathcal{F}(z,0)$ and $\Theta_1=\Theta$. Notice that $\Theta_\lambda = \Theta_0$ in a neighborhood of $\partial P$.

Since $Q\circ \mathcal{F}=E_0-v$, we have $Q(\Theta_\lambda(z)) = E_0 -\frac{\lambda a}{\delta c}\mathcal{L}(z)$ and thus
\[
    \big|Q(\Theta_\lambda(z))-E_0\big|
    =\frac{\lambda a}{\delta c}|\mathcal{L}(z)|
    \leq\frac{a}{\delta c}\norm{L}_\infty.
\]
Given $\varepsilon > 0$, by~\eqref{measure}, the parameter $a\to0$ as $\tau\to\infty$. In particular, we can choose $\tau$ large enough so that $\frac{a}{\delta c}\norm{L}_\infty < \varepsilon/2$. This means that the entire isotopy lies in the open set
\[
    U_\varepsilon:=Q^{-1}\left((E_0-\varepsilon/2,E_0+\varepsilon/2)\right).
\]
Shrinking $\varepsilon$ if needed, we can assume that $0 \not\in U_\varepsilon$.

Now, define the smooth isotopy of embeddings
$$
    e_\lambda:M_0\to U_\varepsilon
$$
by $e_\lambda(\Theta_0(z))=\Theta_\lambda(z)$ on $\Theta_0(P) = \mathcal{F}(P,0) \subseteq \R^4$, and as the identity elsewhere by noticing that $e_\lambda$ is the identity near the boundary of $\Theta_0(P)$. To see that $e_\lambda$ is injective, recall that
$Q(\mathcal{F}(q,y,v))=E_0-v$, so
\[
\mathcal{F}(P\times(-v_0,v_0))\cap M_0=\Theta_0(P).
\]
In particular, $\Theta_\lambda(P)$ cannot intersect
$M_0\setminus\Theta_0(P)$. Since $M_0$ is compact, the isotopy extension theorem
\cite[Chapter~8, Theorem~1.3]{Hirsch} extends $e_\lambda$ to a compactly
supported ambient isotopy $\mathcal{E}_\lambda: U_\varepsilon \to U_\varepsilon$ with $\mathcal{E}_0 = \Id_{U_\varepsilon}$. Now, we extend $\mathcal{E}_\lambda$ by the identity to $\R^4$ and put $G:=\mathcal{E}_1^{-1}: \R^4 \to \R^4$. By construction, this diffeomorphism satisfies
\begin{equation}\label{realizationidentity}
    G(\Theta(z))=\mathcal{F}(z,0),\qquad z\in P.
\end{equation}

Consider now the Hamiltonian function $H:=Q\circ G$. Since $G$ preserves $U_\varepsilon$ and is the identity outside it, we have
\[
    \norm{H-Q}_{C^0} <\varepsilon,\qquad \textrm{and }
    H=Q \text{ on }\{|Q-E_0|\geq\varepsilon\}.
\]
Moreover, $H$ is proper and has the same unique nondegenerate minimum as $Q$ and no other critical points, since $G$ is a diffeomorphism equal to the identity near the origin. The level set $N:=H^{-1}(E_0)=e_1(M_0)$ is regular and diffeomorphic to $\sph$ since, by construction, it is obtained from $M_0$ by replacing $\mathcal{F}(P\times\{0\})$ with $\Theta(P)$. On the unchanged part of $M_0$, including near the boundary of the plug, the flow lines of $H$ coincide with those of $Q$. However, by Proposition~\ref{prop:deformed-embedding}, the characteristic line
field on $\Theta(P)$ pulls back to $\langle X\rangle$. 

We claim that this characteristic line field cannot have a periodic orbit due to Proposition~\ref{theplug}. Indeed, a closed orbit cannot lie inside $\Theta(P)$ since the plug is aperiodic. Given a closed orbit in $N$ not totally contained in $\Theta(P)$, by the property (iii) of the plug, replacing the arc in $\Theta(P)$ from $\Theta(q,-H_0)$ to $\Theta(q,3H_0)$ by the original flow segment $y\mapsto\mathcal F(q,y,0)$, for $-H_0\le y\le 3H_0$, would give a closed orbit of $M_0$ with the same entry points. But there are only two closed orbits in $M_0$, and both were passing through the points $p_1$ or $p_2$, both of which remain trapped in $\Theta(P)$ by Lemma \ref{lem:embedding-surface}. Therefore, there are no periodic orbits in $N$, proving Theorem~\ref{ham}.\hfill$\square$

\begin{remark}
It is important to emphasize that our construction also yields a $C^\infty$ symplectic aperiodic plug
in the sense of Ginzburg and G\"urel~\cite[p.~956]{GG}.
Let us briefly verify the five conditions (P1)--(P5) in
their definition. Using the bridge immersion of~\cite[Fig.~3]{GK}, we can
place a transverse punctured torus inside a standard
symplectic flow box, with a trapped entry on a vertical
line meeting the torus only once. The construction of
Sections~\ref{box} and~\ref{completion} then applies verbatim,
extending $\Theta_\lambda$ by the standard inclusion outside
the thickened torus, thus satisfying the boundary condition
(P1). Aperiodicity (P2), the existence of trapped trajectories
(P3) and the entry-exit condition (P5) follow from the
corresponding properties of our plug, since every traversing
trajectory returns to the same vertical line at a greater
height. Finally, the isotopy $\Theta_\lambda$ and a rescaling
into an arbitrarily small subbox give the required isotopy
and $C^0$-closeness to the standard inclusion (P4), since
homotheties are conformally symplectic.
\end{remark}

\section{The aperiodic trapping cylinder: Proof of Proposition~\ref{cylinder}}\label{cylinderproof}\label{proof}

We now turn to the proof of Proposition~\ref{cylinder}. The purpose of this section is to construct the diffeomorphism of the cylinder with the desired properties: no periodic orbit and a bounded orbit contained in the compact set $R=(\T\setminus J)\times[-B,B]$.

The strategy is to obtain this map as the limit of a sequence of diffeomorphisms, each having a periodic orbit contained in the same compact set $R$. By choosing a point on each of these periodic orbits and passing to a convergent subsequence, we obtain a point whose entire orbit under the limiting diffeomorphism is contained in $R$. To make the limiting diffeomorphism aperiodic, we construct this sequence so that the least period of its periodic orbits tends to infinity. Notice that this alone does not suffice. For instance, the rotation of $\T$ by $1/n$ has least period $n$, whereas its limit fixes every point. To overcome this difficulty, at each step we exclude periodic orbits up to a prescribed period for all diffeomorphisms
of the form~\eqref{family} with $\tau>0$, keeping $c$ fixed
and allowing $K$ to vary in a closed $C^\infty$ neighborhood
of the Hamiltonian chosen at that step. Letting this period tend to infinity, we ensure that the limiting diffeomorphism has no periodic orbits.

In Section~\ref{strategy} we outline the inductive argument.
In Section~\ref{inverse} we explain how to increase the least
period by comparing two return maps of the same flow.
In Section~\ref{criterion} we reduce the inductive step to
a technical lemma, and in Section~\ref{cylinderlimit} we
complete the proof by passing to the limit.

\subsection{The inductive strategy}\label{strategy}

Recall that in Proposition~\ref{cylinder} we are looking for an area-preserving diffeomorphism
\begin{equation}\label{cylmap}
             F_P:=T_c\circ\Phi_K^1
\end{equation}
such that $D_{\tau\beta}\circ F_P$ satisfies the two properties of the proposition for every $\tau>0$. Here and in what follows, we denote by $\mathcal P$ the space of pairs $P=(c,K)$ with $0\le c\le1$ and $K\in C^\infty([0,1]\times\A)$ vanishing for $|y|\ge B-2$, endowed with the $C^\infty$ topology. We call $c$ the flux of $F_P$. We recall that the flux of an area-preserving diffeomorphism
of the cylinder is the signed area between an essential
circle and its image. Since $F_P$ coincides with the vertical
translation $T_c$ for $|y|$ sufficiently large, its flux
is precisely $c$.

As far as the existence of a bounded orbit is concerned, it
suffices to find an orbit of $F_P$ contained in $R$, since
$D_{\tau\beta}$ is the identity on this set. The absence of
periodic orbits is more delicate, as composing $F_P$ with
$D_{\tau\beta}$ might create new ones.

Moreover, recall that we need to exclude short periodic
orbits in a whole neighborhood of each approximation to
ensure that they do not reappear in the limit. We would
therefore like the absence of periodic orbits of period at
most $m$ for all $\tau>0$ to be an open condition on $P$.
Let us see what difficulty arises when trying to prove
this by compactness. Suppose that $P_n\to P$ and that, for each $n$, there exists $\tau_n>0$ such that $D_{\tau_n\beta}\circ F_{P_n}$ has a periodic orbit of period $m$. Even if all these orbits lie in a common compact set, we cannot directly pass to the limit, since the parameters $\tau_n$ might tend to zero or to infinity. In particular, arbitrarily large values of $\tau_n$ are compatible with bounded vertical displacements near the boundary of the support of $\beta$.

The key observation is that, although we have no a priori bound on the parameters $\tau_n$, we can bound the actual vertical displacements of the points of a periodic orbit. It is thus convenient to forget about the parameter $\tau$ and work directly with the displacements, allowing them to vary independently at each iteration.

After a rotation of the cylinder we can assume that $J$ is centered
at zero (we recall that $J\subseteq\T$ is the open arc of length less than
$3/5$ fixed in Section~\ref{hamproof}). Since $|J|<3/5$, we can choose a closed arc $J_0$ centered
at zero such that
\[
    \overline J\subseteq\operatorname{int}J_0,\qquad
    \frac12<|J_0|<\frac23.
\]
We will allow the displacements over $J_0$ and look for the bounded
orbit in the compact set
\[
 R_0:=(\T\setminus\operatorname{int}J_0)\times[-B,B]\subseteq R.
\]
More precisely, we call a sequence $z_0,\ldots,z_m=z_0$ a \emph{cycle of length $m$} of
$F_P$ if $m\ge1$ and
\begin{equation}\label{cycle}
   z_{i+1}=F_P(z_i)+(0,b_i),\qquad b_i\ge0,\quad 0\le i<m,
\end{equation}
where $b_i$ can be positive only when the angular coordinate of
$F_P(z_i)$ belongs to $J_0$. Notice that the displacements are
independent of one another, so that even two visits to the same
angle may give rise to different displacements. Clearly, every
periodic orbit of $F_P$ or of any of the maps~\eqref{family}
gives a cycle of $F_P$. The converse, however, need not hold, since the vertical
displacements are chosen independently at each iteration.
Throughout the remainder of Section \ref{cylinderproof}, we shall use this
more general notion of cycle to exclude short periodic orbits
simultaneously for all $\tau>0$.

An additional advantage of working with cycles is that, \emph{for positive flux,
the absence of cycles of length at most $m$ is an open condition}.
To see this, notice first that every cycle is contained in the band
$|y|\le B$. Indeed, since $\Phi_K^1$ fixes both ends of the cylinder,
above this band the height increases strictly at each iteration,
whereas below it every predecessor has strictly smaller height.
Moreover, the height just before each displacement is at least $-B$,
since $\Phi_K^1$ preserves the band, and at most $B$, since the
displacement is upwards. In particular, $0\le b_i\le 2B$.

Suppose now that a sequence of pairs converges to a pair of positive
flux and that each of the corresponding maps has a cycle of length
at most $m$. By compactness, passing to a subsequence we can assume
that all the cycles have the same length and that both the points
and the displacements converge. By continuity, their limits
satisfy~\eqref{cycle}. Furthermore, if a limiting displacement is
positive, the corresponding displacements are eventually positive,
so their angles belong to $J_0$. Since $J_0$ is closed, so does the
limiting angle. We have thus obtained a cycle of the limiting map,
proving the assertion.

Our goal is now to increase the length of the shortest cycle
while retaining a periodic orbit in $R_0$. To this end, we
shall pass from $F_P$ to a new diffeomorphism $F_{\wh P}$. We will obtain periodic orbits of $F_{\wh P}$ from those of $F_P$, whereas to exclude short cycles we will associate to each cycle of $F_{\wh P}$ a strictly shorter one of $F_P$ whenever $c>0$.

We start with a pair $P_*=(0,K_*)$ such that $F_{P_*}$ has a fixed point in $R_0$. We will specify our choice of $P_*$ in Section~\ref{reference}. Given any neighborhood $\mathcal V$ of $P_*$ in $\mathcal P$,
we seek a continuous map
\[
    \mathcal R:\mathcal U\longrightarrow\mathcal V
\]
defined on a neighborhood $\mathcal U$ of $P_*$ and satisfying
the conditions needed to carry out the inductive step.
More precisely, writing $\wh P=(\wh c,\wh K):=\mathcal R(P)$,
we require $\wh c$ to be positive and independent of $P$
and the following two properties to hold:
\begin{enumerate}
    \item If $F_P$ has a periodic orbit contained in $R_0$, so does
    $F_{\wh P}$.
    \item If $c>0$, every cycle of $F_{\wh P}$ gives rise to a
    strictly shorter cycle of $F_P$.
\end{enumerate}

Let us see how to use such maps to construct the desired sequence
of diffeomorphisms. We choose successively maps $\mathcal R_i:\mathcal U_i\to
\mathcal V_i$ as above, with $\mathcal V_{i+1}\subseteq
\mathcal U_i$ so that the compositions below are well defined. At the $n$-th step we consider the pair
\[
       P^{(n)}=(\mathcal R_1\circ\cdots\circ\mathcal R_n)(P_*).
\]
Starting with the fixed point of $F_{P_*}$ and
applying the first property $n$ times, we obtain a periodic orbit
of $F_{P^{(n)}}$ contained in $R_0$. Reading the composition in
the opposite direction, we can apply the second property $n-1$
times, since only $P_*$ has zero flux. As the length decreases by
at least one at each step, every cycle of $F_{P^{(n)}}$ has length
at least $n$.

Notice that to pass from $P^{(n)}$ to $P^{(n+1)}$ we simply
replace $P_*$ in the above expression by $\mathcal R_{n+1}(P_*)$.
Since we can choose $\mathcal R_{n+1}(P_*)$ arbitrarily close
to $P_*$, the continuity of the composition allows us to make
each approximation arbitrarily close to the preceding one.
We will make this argument precise in Section~\ref{cylinderlimit}.

\subsection{Two return maps}\label{inverse}

We now explain the geometric idea behind the construction
of $\mathcal R$. To increase the period of a periodic orbit,
we shall exploit the fact that a closed trajectory of a flow
may intersect one transverse section many more times than
another. We shall specify the requirements on the
flow in Section~\ref{criterion} and show how to meet them
in Section~\ref{realization}.

\begin{figure}[htbp]
\centering
\begin{tikzpicture}[proof picture,scale=.87,
    hiddenpart/.style={dash pattern=on 2.2pt off 1.8pt,
                       line width=.52pt,opacity=.56},
    trajectory/.style={line width=.9pt},
    variable=\u,smooth]

  \pgfmathsetmacro{\sa}{sin(50)}
  \pgfmathsetmacro{\ca}{cos(50)}

  \foreach \h in {-1,1}{
    \draw[black!72,line width=.5pt] plot[domain=0:360,samples=97]
      ({3.6*cos(\u)+\h*\sa*cos(\u)/veclen(\sa*cos(\u),sin(\u))},
       {3.6*\sa*sin(\u)+\h*sin(\u)/veclen(\sa*cos(\u),sin(\u))})
      -- cycle;
  }

  \draw[orbitink,line width=.98pt]
    (0,\ca) ellipse [x radius=3.6,y radius={3.6*\sa}];

  \def\cut#1#2{\draw[sectionink,line width=1.05pt,#1]
    plot[domain=#2,samples=41]
      ({(3.6+cos(\u))*cos(-48)},
       {(3.6+cos(\u))*\sa*sin(-48)+\ca*sin(\u)});}

  \cut{hiddenpart}{148.05:328.05}
  \cut{}{-31.95:148.05}

  \def\strand#1#2{\draw[trajectory,#1]
    plot[domain=#2,samples=33]
      ({(3.6+cos(32.4+5*\u))*cos(\u-48)},
       {(3.6+cos(32.4+5*\u))*\sa*sin(\u-48)
         +\ca*sin(32.4+5*\u)});}

  \strand{hiddenpart}{26.035:68.845}
  \strand{hiddenpart}{108.762:145.472}
  \strand{hiddenpart}{179.916:212.108}
  \strand{hiddenpart}{243.060:275.196}
  \strand{hiddenpart}{309.581:346.225}

  \strand{}{346.225:386.035}
  \strand{}{68.845:108.762}
  \strand{}{145.472:179.916}
  \strand{}{212.108:243.060}
  \strand{}{275.196:309.581}

  \draw[-{Stealth[length=5.8pt,width=5pt]}]
    (-1.2463,2.6871) -- (-1.2737,2.5387);
  \draw[-{Stealth[length=5.8pt,width=5pt]}]
    (-2.7033,-2.8234) -- (-2.597,-2.7841);

  \foreach \k in {0,...,4}{
    \pgfmathsetmacro{\ang}{-36.48+72*\k}
    \fill[orbitink]
      ({3.6*cos(\ang)},{3.6*\sa*sin(\ang)+\ca})
      circle (2.45pt);
  }

  \fill[sectionink] (2.974,-2.186) circle (2.65pt);

  \draw[orbitink,line width=.46pt]
    (-3.38,1.586) -- (-4.65,2.25)
    node[left=1pt] {$\Sigma_t$};

  \draw[sectionink,line width=.46pt]
    (2.072,-1.21) -- (1.51,-.47)
    node[above left=0pt] {$\Sigma_x$};

\end{tikzpicture}
\caption{Projection of a closed trajectory and the two sections
$\Sigma_t$ and $\Sigma_x$ onto the $(t,x)$-torus. The trajectory
intersects $\Sigma_t$ five times and $\Sigma_x$ just once.}
\label{fig:descent}
\end{figure}
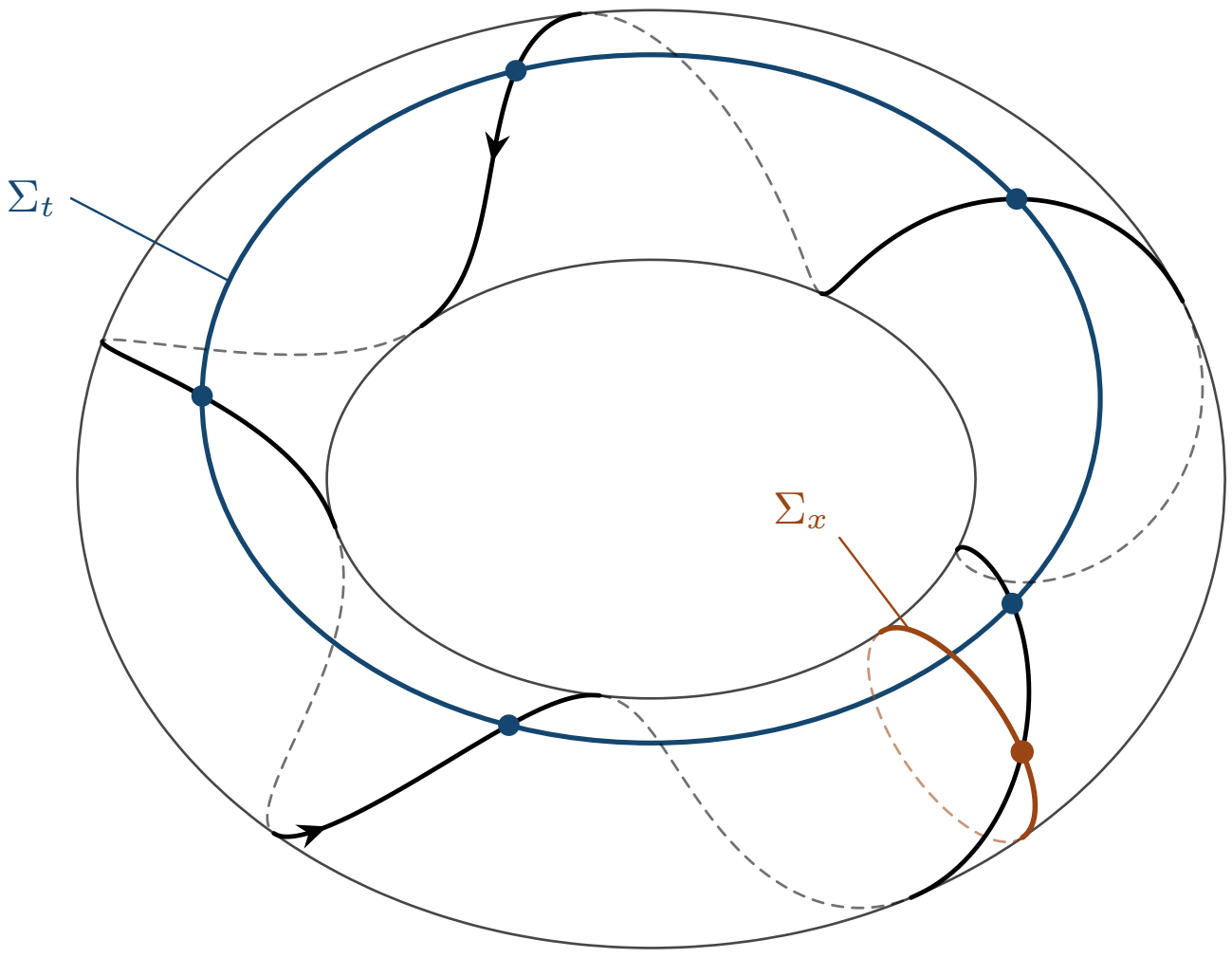

More precisely, consider a complete smooth volume-preserving
flow on $\T^2\times\R$, with coordinates $(t,x,y)$, such that
$\dot t=1$ and $\dot x$ is bounded below by a positive constant. Both cylinders
\[
                \St:=\{t=0\},\qquad \Sx:=\{x=0\}
\]
are global sections of the flow. Starting at a point of $\St$, we
return to this section after one unit of time. On the other hand, to
return to $\Sx$ we have to make a full turn in the $x$ coordinate,
which may take a long time. For instance, the closed trajectory in
Figure~\ref{fig:descent} meets $\St$ five times and $\Sx$ only once.

Suppose that a closed trajectory meets $\St$ exactly $m$ times and $\Sx$ exactly $q$ times during one minimal period. Thus, the same trajectory gives rise to a periodic orbit of period $m$ for the return map to $\St$ and of period $q$ for the return map to $\Sx$. Since $\dot t=1$, the trajectory itself has period $m$ and therefore takes $m$ units of time to complete $q$ full turns in the $x$ coordinate. By making the angular motion sufficiently slow that each of these turns takes more than one unit of time, we obtain $0<q<m$, which suggests a way to obtain the strictly shorter cycles
required by property~(ii) in Section~\ref{strategy}.

The plan is to take as $F_{\wh P}$ the return map to $\St$. Simultaneously, on a thin band of $\Sx$ we want to reproduce $F_P$ followed by one of the upward displacements allowed in~\eqref{cycle}. Notice that a periodic orbit of $F_P$ in $R_0$ is unaffected by a displacement supported in the interior of $J_0$. Therefore, by following the corresponding closed trajectory and recording its intersections with $\St$, we will obtain a periodic orbit of $F_{\wh P}$ in $R_0$. 

Conversely, starting with a cycle of $F_{\wh P}$ of length $m$, we want to obtain a shorter cycle of $F_P$. For this, we need to show that the trajectory meets the prescribed band on $\Sx$ at every turn and that its motion is never interrupted by the jumps allowed in~\eqref{cycle}. To rule out these jumps, we will use the upward displacement on $\Sx$ to ensure that any trajectory that remains in the band traverses $J_0$ without meeting $\St$, thus avoiding precisely those points at which a jump is allowed.

To ensure the convergence of the sequence of diffeomorphisms
$F_{P^{(n)}}$ introduced in Section~\ref{strategy}, we also
need to keep the return map to $\St$ arbitrarily close to
the reference map $F_{P_*}$. To this end, take a small closed interval $I=[x_-,x_+]$ of positive length centered at $1/2$ in the $x$-circle and disjoint from $J_0$. We will choose a reference flow whose angular speed vanishes over $I$ near $y=0$. Replacing this speed by a small positive one, we can make the time needed to cross $I$ arbitrarily large. A small change in the speed can then cause a considerable delay in reaching $\Sx$, even though it has very little effect on the motion during one unit of time. Since $t$ is an angular coordinate on $\Sx$, this delay gives a displacement in the first coordinate of the return map.

Next, we shall exploit the long time spent crossing $I$ to reproduce
the dynamics of $F_P$ on a thin band of $\Sx$, up to an
upward displacement, while keeping the return map to $\St$
close to $F_{P_*}$. However, before entering $I$ and after leaving it, the trajectories travel along two arcs of the $x$-circle during which both $t$ and $y$ may change. It would therefore be convenient to find coordinates in which the return map to $\Sx$ is entirely determined by what happens during the transit through $I$. For this, it suffices to find two coordinates that remain constant along the trajectories outside $I$.

To see how to construct such coordinates on $\Sx$, let us
first specify the class of flows whose return maps we shall
compare. We consider smooth divergence-free vector fields
on $\T^2\times\R$ of the form
\begin{equation}\label{phys}
       \dot t=1\,,\qquad \dot x=H_y>0\,,\qquad \dot y=-H_x+f(x)\,,
\end{equation}
where $H(t,x,y)=y$ for large $|y|$. We assume that $H$ is independent of $t$ outside $I$ and that $f$ is supported in $I$. In particular, the vector field is complete and $H_y$ has a positive lower bound.

A natural choice for the vertical, i.e.,  $\R$-coordinate on $\Sx$, is the energy $E:=H(t,x,y)$. Indeed, although the height of a trajectory may vary considerably outside $I$, its energy remains constant, since along a trajectory of~\eqref{phys} we have $\dot E=H_t+H_y f$ and both terms vanish outside $I$. Moreover, since $H_y>0$, we can use the energy as a coordinate in place of the height and write $y=Y(t,x,E)$.

As for the angular, i.e., the $\T$-coordinate, observe that if a trajectory starts at $x=0$ at time $t_0$ and moves in the $x$ direction with a prescribed angular speed $a(x)>0$, by the time it reaches $x$ we have
\[
       t=t_0+\Theta(x)\pmod1,\qquad \Theta(x):=\int_0^x\frac{dv}{a(v)}.
\]
Thus, we can recover the initial angular coordinate of the trajectory at any point along its way by simply subtracting $\Theta(x)$ from $t$. This motivates the introduction of the
\emph{phase}
\[
                   s:=t-\Theta(x)\pmod1.
\]
Since $x$ is defined modulo one and
$\Theta(x+1)-\Theta(x)=\Theta(1)$, we shall choose $a$ so that $\Theta(1)\in\Z$, ensuring that $s$ is well defined on the $x$-circle and agrees with $t$ on $\Sx$. Thus, if a trajectory reaches $x$ at time $t_0+\Theta(x)+\Delta t$,
its phase is $t_0+\Delta t$ modulo one.

Finally, recall that we want to reproduce $F_P$ on a thin band of $\Sx$. For this purpose, we rescale the energy by setting $p:=E/\e$, where $\e>0$ is a small parameter, so that the coordinates $(s,p)$ identify the band $|E|\le B\e$ on $\Sx$ with the cylinder $\T\times[-B,B]$.

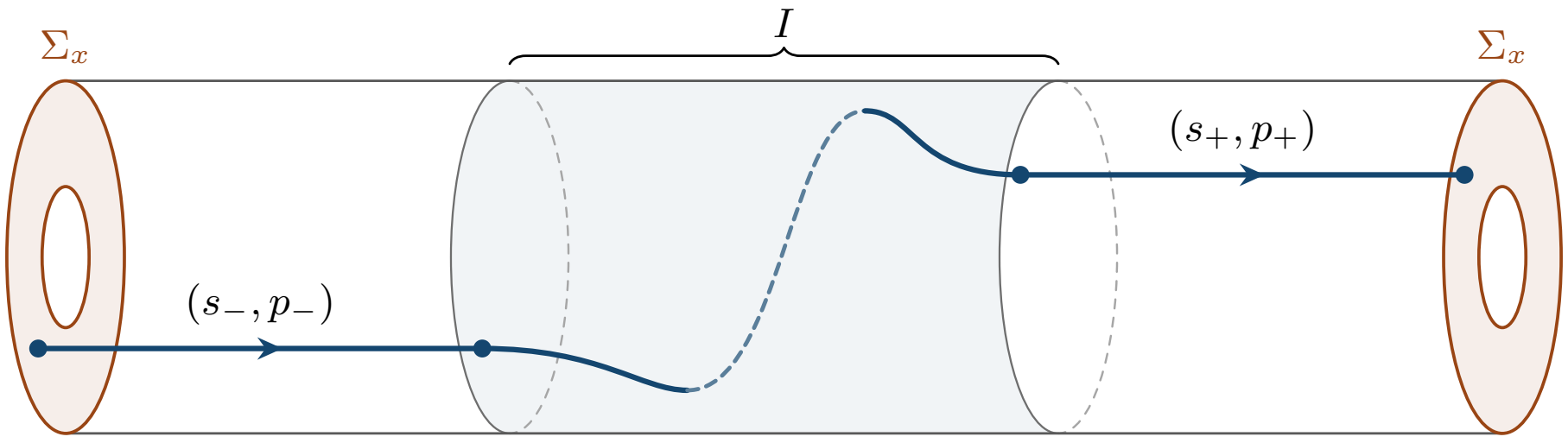
\begin{figure}[htbp]
\centering
\begin{tikzpicture}[proof picture]
  \fill[orbitink!6]
    (3.4,1.35) -- (7.6,1.35)
    arc[start angle=90,end angle=270,x radius=.45,y radius=1.35]
    -- (3.4,-1.35)
    arc[start angle=270,end angle=90,x radius=.45,y radius=1.35];
  \foreach \u in {3.4,7.6}{
    \draw[auxiliary] (\u,1.35)
      arc[start angle=90,end angle=270,x radius=.45,y radius=1.35];
    \draw[guide,black!35] (\u,1.35)
      arc[start angle=90,end angle=-90,x radius=.45,y radius=1.35];
  }
  \draw[span brace] (3.4,1.48) -- (7.6,1.48)
    node[midway,above=4pt] {$I$};

  \foreach \h in {-1.35,1.35}
    \draw[black!65] (0,\h) -- (11,\h);
  \foreach \u in {0,11}{
    \draw[sectionink,fill=sectionink!9,even odd rule,line width=.7pt]
      (\u,0) ellipse [x radius=.45,y radius=1.35]
      (\u,0) ellipse [x radius=.18,y radius=.54];
    \node[sectionink,above=2pt] at (\u,1.35) {$\Sx$};
  }

  \coordinate (A) at (-.21,-.7);
  \coordinate (B) at (3.19,-.7);
  \coordinate (C) at (7.31,.63);
  \coordinate (D) at (10.71,.63);
  \draw[orbit,marked path=.55] (A) -- (B)
    node[midway,above=3pt] {$(s_-,p_-)$};
  \draw[orbit] (B) .. controls (4.09,-.7) and (4.41,-1.02) .. (4.76,-1.02);
  \draw[orbit,orbitink!70,dash pattern=on 2.4pt off 1.8pt,line width=.9pt]
    (4.76,-1.02) .. controls (5.48,-1.02) and (5.55,1.12) .. (6.12,1.12);
  \draw[orbit] (6.12,1.12) .. controls (6.51,1.12) and (6.48,.63) .. (C);
  \draw[orbit,marked path=.55] (C) -- (D)
    node[midway,above=3pt] {$(s_+,p_+)$};
  \foreach \P in {A,B,C,D}
    \fill[orbitink] (\P) circle (1.95pt);
\end{tikzpicture}
\caption{One turn in $x$, with angular coordinate $s$ and radial coordinate $p$.
In these coordinates the transit through $I$ gives the return map to $\Sx$.}
\label{fig:thickened}
\end{figure}

Our next goal is to ensure that $(s,p)$ remain constant
along trajectories outside $I$ in the prescribed band,
so that the transit through $I$ alone determines the return
map to $\Sx$. To this end, it suffices to require that $Y=E/a(x)$ outside
$I$ in this band. Indeed, we then have $\dot x=H_y=a(x)$,
so both $s$ and $p$ remain constant, as desired. To compute the return map to $\Sx$, consider a trajectory
that enters $I$ at $(s_-,p_-)$ and leaves it at $(s_+,p_+)$.
If $|p_\pm|\le B$, the constancy of $(s,p)$ outside $I$
implies that the trajectory starts on $\Sx$ at $(s_-,p_-)$
and returns to it at $(s_+,p_+)$. The return map is therefore
simply the transit map across $I$ (Figure~\ref{fig:thickened}).

Recall that to obtain a shorter cycle of $F_P$ from a cycle
of $F_{\wh P}$, we need to rule out the vertical jumps
allowed in~\eqref{cycle}. Since these can only occur when a
trajectory meets $\St$ over $J_0$, let us determine which
phases allow such an intersection. Indeed, consider a trajectory in the band $|E|\le B\e$ traversing $J_0$. Since $J_0$ is centered at zero, halfway across this arc the trajectory meets $\Sx$, at which point its $t$-coordinate is precisely its phase $s$. We choose the angular speed $a$ on $J_0$ to be a constant $v_0$ sufficiently large that it takes less than half a unit of time to traverse the whole arc. We postpone the precise choice of $v_0$ to Section~\ref{reference}.

Since $a=v_0$ on $J_0$, we have $t=s+x/v_0\pmod1$ throughout
this arc, where we take $|x|\le |J_0|/2$. Consequently, a
trajectory can meet $\St$ over $J_0$ only if its phase satisfies
\begin{equation}\label{fast}
    \dist(s,\Z)\le\frac{|J_0|}{2v_0}<\frac14.
\end{equation}

We have thus identified the phases at which a jump can occur.
In the next subsection we shall prescribe a transit through
$I$ that sends trajectories with these outgoing phases above
the band. Assuming that such a transit can be realized, we
shall then show that the resulting map $\mathcal R$ satisfies
both properties required in Section~\ref{strategy}.

\subsection{The transit through \texorpdfstring{$I$}{I}}\label{factor}\label{criterion}

In this section we explain how to prescribe the transit
through $I$ so as to send trajectories with outgoing phases
satisfying~\eqref{fast} above the band while preserving the
periodic orbits of $F_P$ contained in $R_0$. This is possible
because all these phases lie in the interior of $J_0$, whereas
the periodic orbits we wish to preserve avoid this region.

Recall that we can follow $F_P$ by an upward displacement supported in the interior of $J_0$ without affecting its periodic orbits contained in $R_0$, while every periodic orbit of the resulting map still gives a cycle of $F_P$. We will use this additional displacement, which we call a \emph{kick}, to send above the band those trajectories whose phases might give rise to jumps on $\St$. Because of~\eqref{fast}, it suffices to take the kick to be a sufficiently large multiple of a nonnegative smooth function $\eta$ of integral one supported in $\operatorname{int}J_0$ with $\eta_0:=\min_{[-1/4,1/4]}\eta>0$. Such a choice is possible since $|J_0|>1/2$ and is independent of $\beta$, whose support may be arbitrarily small. 

More precisely, we take the kick to be $D_{(\Lambda-c)\eta}$, where $\Lambda$ is sufficiently large that $(\Lambda-1)\eta_0>2B$. Since $c\le1$, the kick then exceeds the entire width of the band in the $p$ coordinate whenever the phase belongs to $[-1/4,1/4]$. The reason for subtracting $c$ is that the total vertical displacement following $\Phi_K^1$ is then $c+(\Lambda-c)\eta(s)$, whose mean is $\Lambda$ independently of $c$.

We still need to prevent these trajectories from returning to the band and to exclude cycles lying entirely outside it. For this purpose, when $c>0$ we will require that every trajectory entering $I$ with $|E_-|\ge B\e$ leave it with strictly larger energy.

The following lemma is the main ingredient in the construction
of the map $\mathcal R$. It shows that we can realize the prescribed
transit through $I$, together with the escape condition outside
the band, while retaining control of the return map to $\St$.
More precisely, this return map is of the form $F_{\wh P}$,
where $\wh P$ depends continuously on $P$ and can be kept
arbitrarily close to the reference pair $P_*$. It is precisely
this correspondence $P\mapsto\wh P$ that defines the map
$\mathcal R$ sought in Section~\ref{strategy}.

\begin{lemma}[Realization of the transit]\label{transit}
For $B$ sufficiently large there exists a pair $P_*=(0,K_*)\in\mathcal P$
such that $F_{P_*}$ has a fixed point in $R_0$ and the following holds.

Given any neighborhood $\mathcal V$ of $P_*$, we can find a
neighborhood $\mathcal U$ of $P_*$ and a continuous map
\[
       \mathcal R:\mathcal U\longrightarrow\mathcal V,
\]
together with constants $\e>0$ and $\Lambda>1$ satisfying
$(\Lambda-1)\eta_0>2B$, and a smooth angular speed
$a:\T\to(0,\infty)$ with $a=v_0$ on $J_0$ and $\Theta(1)\in\Z$.

The map $\mathcal R$ relates the two return maps in the
following sense. For each $P=(c,K)\in\mathcal U$, there
exists a vector field of the form~\eqref{phys} whose flow
satisfies the following properties.
\begin{enumerate}
    \item The return map to $\St$ is $F_{\wh P}$, where
    $\wh P:=\mathcal R(P)$ has flux $\wh c=\Lambda\e$.
    \item Outside $I$, whenever $|E|\le B\e$, the height
    $y=Y(t,x,E)$ corresponding to the energy $E$ satisfies
    \[
        Y(t,x,E)=E/a(x),\qquad |Y(t,x,E)|<B.
    \]
    \item Every trajectory entering $I$ with $|E_-|\le B\e$ takes
    more than one unit of time to cross $I$, satisfies $|y|<B$
    throughout the transit and leaves $I$ at
    \begin{equation}\label{inside}
       (s_+,p_+)=D_{(\Lambda-c)\eta}\circ F_P(s_-,p_-)\,.
    \end{equation}
    \item If $c>0$, then
    \begin{equation}\label{escape}
       |E_-|\ge B\e\quad\Longrightarrow\quad E_+>E_-\,.
    \end{equation}
\end{enumerate}
\end{lemma}

We postpone the proof of Lemma~\ref{transit} to Section~\ref{realization}. Assuming this lemma, let us show that the map $\mathcal R$ satisfies the two properties required in Section~\ref{strategy}.

We first see what happens to a periodic orbit of $F_P$ contained in $R_0$. Since $\eta$ vanishes outside $\operatorname{int}J_0$, the kick has no effect on this orbit. Thus, identifying $R_0$ with the corresponding subset of the thin band on $\Sx$ in the coordinates $(s,p)$, the trajectory starting at any point $z$ of the orbit returns to $\Sx$ at $F_P(z)$ by~\eqref{inside}. Following the whole periodic orbit, we obtain a closed trajectory of the flow, whose intersections with $\St$ give a periodic orbit of $F_{\wh P}$.

It remains to check that these intersections also belong to $R_0$. Consider the portion of the trajectory between two consecutive visits $z$ and $F_P(z)$ to $\Sx$. By Lemma~\ref{transit}, its height satisfies $|y|<B$ throughout the journey. During the transit through $I$ we have $x\notin J_0$, whereas on the two exterior arcs the phases are the angular coordinates of $z$ and $F_P(z)$, respectively. Both have distance at least $|J_0|/2>1/4$ from $\Z$, so by~\eqref{fast} the trajectory never meets $\St$ over $J_0$. This proves the first property of $\mathcal R$. Notice that the argument applies also when $c=0$, in particular to the fixed point of $F_{P_*}$.

Let us now prove the second property of $\mathcal R$. Assume that $c>0$ and consider a cycle of $F_{\wh P}$ of length $m$. If this cycle corresponds to a closed trajectory of the flow whose successive intersections with $\Sx$ lie in the prescribed band, we can simply count these intersections to obtain a shorter cycle of $F_P$. However, we first need to show that the trajectory remains in the band at each return to $\Sx$ and that the jumps allowed in~\eqref{cycle} never occur. 

Recall that $F_{\wh P}$ is the return map to $\St$ of the
flow provided by Lemma~\ref{transit}. Starting at a point
of the cycle on $\St$, we follow this flow for one unit of
time and then perform the vertical jump in~\eqref{cycle}
to reach the next point. Repeating this procedure $m$ times we obtain a closed curve. Since $x$ increases strictly along the flow and is unchanged by the jumps, this curve makes a positive integer number $q$ of turns in $x$. During each turn it crosses $I$ exactly once, without any jumps, since $I$ is disjoint from $J_0$.

The first step in proving property~(ii) of $\mathcal R$ is
to show that all these transits start and end in the band
$|E|\le B\e$, where we have prescribed the motion. We will then be able to use the kick to rule out the jumps between consecutive transits. The key observation is that the energy cannot decrease between the exit of one transit and the entrance of the next. Indeed, it remains constant along the flow and can only increase at a jump, since $H_y>0$. Consider now the $q$ successive entrance energies in cyclic order. If the largest one were at least $B\e$, by~\eqref{escape} the next one would be strictly larger. Thus, all the entrance energies are less than $B\e$.

We next show that all the entrance energies are strictly
greater than $-B\e$. To this end, notice that a trajectory
entering $I$ with $|E_-|<B\e$ cannot leave it with
$E_+\le -B\e$. Indeed, $\Phi_K^1$ preserves $\{p>-B\}$ since $K$ vanishes near $p=-B$, and both displacements in~\eqref{inside} are nonnegative. Hence, if the smallest entrance energy were at most $-B\e$, the preceding one would also have to be at most $-B\e$. But then the energy would increase strictly during the preceding transit by~\eqref{escape} and could not decrease afterwards, contradicting the minimality of the chosen entrance energy.

Combining these upper and lower bounds, we conclude that
$|E_-|<B\e$ for each of the $q$ transits through $I$.
Hence the transit formula~\eqref{inside} applies to all of them. Moreover, since the energy at the exit cannot exceed the energy at the next entrance, the kick cannot send the trajectory above the band. More precisely, writing $(s_1,p_1):=F_P(s_-,p_-)$ and denoting the next entrance energy by $E_-^{\rm next}$, we have
\[
       -B<p_1\le p_1+(\Lambda-c)\eta(s_1)
           =p_+\le E_-^{\rm next}/\e<B.
\]
In particular, the kick increases $p$ by less than $2B$. By the choice of $\Lambda$, this is only possible if the outgoing phase $s_+=s_1$ satisfies $\dist(s_+,\Z)>1/4$.

Recall that to obtain the shorter cycle required by
property~(ii), we want to follow a single closed trajectory
of the flow and count its intersections with $\Sx$.
This requires ruling out the vertical jumps allowed
by~\eqref{cycle}, which is precisely where we use the
lower bound $\dist(s_+,\Z)>1/4$. Indeed, suppose that a
nonzero jump occurs before the next transit. Up to the
first such jump, the energy remains in the band and the
phase is constant, equal to $s_+$. Since the jump requires
the trajectory to meet $\St$ over $J_0$,~\eqref{fast} would
imply that $\dist(s_+,\Z)<1/4$, a contradiction.

Having ruled out the jumps, we can now obtain the shorter
cycle of $F_P$ as anticipated. Indeed, our original cycle
of $F_{\wh P}$ corresponds to a single trajectory of the
flow that closes up after $m$ units of time. Its $q$
successive intersections with $\Sx$ follow the return map
$D_{(\Lambda-c)\eta}\circ F_P$ and hence form a cycle of
$F_P$ of length $q$, since $\eta$ is nonnegative and
supported in $J_0$. Finally, each of the $q$ transits
through $I$ takes more than one unit of time by
Lemma~\ref{transit}~(iii), so $0<q<m$. This proves
property~(ii) and completes the construction of
$\mathcal R$, assuming Lemma~\ref{transit}.

\subsection{Proof of Proposition~\ref{cylinder}}\label{cylinderlimit}

Assuming Lemma~\ref{transit}, we have shown in
Section~\ref{criterion} how to increase the length of the
shortest cycle while retaining a periodic orbit in $R_0$.
We now complete the inductive construction outlined in
Section~\ref{strategy} by ensuring that the resulting sequence
of diffeomorphisms converges to a diffeomorphism with no cycles.
The existence of a bounded orbit will then follow by
compactness.

Take $P_*$ as in Lemma~\ref{transit}. Applying the lemma successively, we choose maps $\mathcal R_i:\mathcal U_i\to\mathcal V_i$ with $\mathcal V_{i+1}\subseteq\mathcal U_i$ and set
\begin{equation}\label{finitepairs}
        P^{(n)}=(\mathcal R_1\circ\cdots\circ\mathcal R_n)(P_*),
        \qquad n\ge1\,.
\end{equation}
By the two properties of $\mathcal R_i$ established in Section~\ref{criterion}, each $F_{P^{(n)}}$ has a periodic orbit contained in $R_0$ and all its cycles have length at least $n$, as explained in Section~\ref{strategy}.

Notice that all the pairs $P^{(n)}$ have the same positive flux, determined by $\mathcal R_1$. We fix a complete metric inducing the $C^\infty$ topology on the space of pairs with this flux. Such a metric exists since the Hamiltonians under consideration form a closed subspace of a Fr\'echet space.

Suppose that we have already chosen $\mathcal R_1,\ldots,\mathcal R_n$. By the openness proved in Section~\ref{strategy}, we can take a closed ball $B_n$ of positive radius less than $2^{-n}$ centered at $P^{(n)}$ such that no pair in $B_n$ gives rise to a cycle of length less than $n$. We want all subsequent approximations to remain in this ball.

Recall that to pass to the next approximation we simply replace $P_*$ in~\eqref{finitepairs} by $\mathcal R_{n+1}(P_*)$, so that
\[
 P^{(n+1)}=(\mathcal R_1\circ\cdots\circ\mathcal R_n)
                         \big(\mathcal R_{n+1}(P_*)\big).
\]
By continuity of the composition, choosing the neighborhood $\mathcal V_{n+1}$ of $P_*$ sufficiently small ensures that $P^{(n+1)}$ lies in the interior of $B_n$. We can therefore choose the next ball $B_{n+1}$ contained in $B_n$. By completeness, the sequence $P^{(n)}$ converges to a pair $P$ belonging to all the balls $B_n$. In particular, $F_P$ has no cycles, since a cycle of length $m$ would be excluded by any of the balls with $n>m$. Hence $D_{\tau\beta}\circ F_P$ has no periodic orbits for any $\tau>0$.

Finally, for each $n$ choose a point $z_n$ on a periodic orbit of $F_{P^{(n)}}$ contained in $R_0$. By compactness, passing to a subsequence we can assume that $z_n\to z\in R_0$. Writing $P^{(n)}=(c,K^{(n)})$ and $P=(c,K)$, we have
$K^{(n)}\to K$ in $C^\infty$. Hence, by continuous dependence
of solutions on the vector field and the initial conditions,
for every fixed $j\in\Z$ we obtain
\[
                 F_{P^{(n)}}^j(z_n)\longrightarrow F_P^j(z).
\]
Since $R_0$ is closed, the entire orbit of $z$ is contained in $R_0$. Moreover, $D_{\tau\beta}$ is the identity on $R_0$, so this bounded orbit is common to all the diffeomorphisms in~\eqref{family}. Finally, undoing the rotation of the angular coordinate
introduced in Section~\ref{strategy} to center $J$ at zero
places this orbit in the original set $R$, completing the
proof of Proposition~\ref{cylinder}.

\section{Realization of the transit: Proof of Lemma~\ref{transit}}\label{realization}

We now turn to the proof of Lemma~\ref{transit}. Recall that our aim is to prescribe the transit through $I$ in the coordinates $(s,p)$ while keeping the return map to $\St$ arbitrarily close to a fixed reference map. As we have seen, a small perturbation of the angular speed over $I$ may give rise to a large displacement in the phase $s$. Similarly, since $p=E/\e$, a change of order $\e$ in the energy gives rise to a displacement of order one in $p$.

The difficulty is that, although these two observations allow us to produce large displacements in both coordinates by means of small perturbations, the derivatives of these perturbations may be very large. To overcome this difficulty, we will decompose the prescribed motion into simpler ones. Indeed, a delay depending only on the energy gives a horizontal shear of the cylinder. Similarly, keeping the phase fixed and changing the energy by an amount depending only on the phase gives a vertical shear. As we will see, performing these motions separately allows us to control the derivatives of the perturbation.

We first concentrate on the Hamiltonian part $\Phi_K^1$, leaving the translation $T_c$ and the kick in~\eqref{inside} for Section~\ref{cycles}. We begin by choosing the reference pair $P_*=(0,K_*)$ in such a way that, for $K$ sufficiently close to $K_*$, we can write $\Phi_K^1$ as a composition of shears and a single small Hamiltonian correction.

In Section~\ref{reference} we construct the reference pair
$P_*$. In Section~\ref{prescribing} we explain how to prescribe
a Hamiltonian motion in the coordinates $(s,p)$, and in
Section~\ref{factorization} we decompose $\Phi_K^1$ into
shears and a small Hamiltonian correction. We combine these
ingredients in Section~\ref{cycles} to construct the transit
through $I$. Finally, in Section~\ref{transitproof} we verify
all the properties required by Lemma~\ref{transit}.

\subsection{The reference motion}\label{reference}
Our goal is to construct the reference pair $P_*=(0,K_*)$
of Lemma~\ref{transit}. To this end, we shall first construct
an autonomous Hamiltonian $H_*$ whose flow is stationary
over $I$ near $y=0$. This will provide the desired fixed
point and allow us to produce arbitrarily long transit times
through $I$ by a small perturbation of $H_*$. Recall that we want the angular speed over $J_0$ to be a constant $v_0$ such that it takes less than half a unit of time to traverse this arc. We will also require the reference angular speed to have mean one, a normalization that will be useful in Section~\ref{factorization}.

Choose $v_0>2|J_0|$ satisfying
\[
             v_0|J_0|<1<v_0(1-|I|).
\]
Such a choice is possible since $|J_0|<2/3$ and $|I|+|J_0|<1$. We can therefore take a smooth function $a_*:\T\to[0,v_0]$ vanishing precisely on $I$, equal to $v_0$ in a neighborhood of $J_0$ and having mean one, by suitably adjusting its values on the two arcs between $I$ and $J_0$.

We want the reference Hamiltonian to be equal to $a_*(x)y$ near $y=0$ and to $y$ for large $|y|$. Since we will later perturb the angular speed over $I$, we carry out this construction for any smooth function $a:\T\to[0,v_0]$.

We shall interpolate between $a(x)y$ and $y$ in such a way
that the angular speed remains positive whenever $a>0$.
Moreover, to facilitate the approximation by shears in
Section~\ref{factorization}, we seek a Hamiltonian that is
a sum of terms whose individual flows are compositions of
shears. To see how to achieve this, observe that
\[
    a(x)y=y+\tfrac12\big(y+d_a(x)\big)^2
            -\tfrac12\big(y-d_a(x)\big)^2,\qquad
    d_a(x):=\frac{a(x)-1}{2}.
\]
The last two terms are obtained from the same function of $y$ by translating the vertical coordinate in opposite directions. To retain this property on the whole cylinder, we replace the quadratic function by a compactly supported one \emph{before} translating its argument.

The function $W$ that we next introduce will serve two
purposes. Its quadratic behavior near the origin and its
compact support will ensure that $H_a$ has the prescribed
form near $y=0$ and at both ends of the cylinder, while a
bound on its second derivative will allow us to control the
angular speed in the transition region. To this end, choose an even $W\in C^\infty_c(\R)$ with $|W''|\le1$ and $W''=1$ on $[-2,2]$. To construct such a function, start with an even cutoff equal to one on $[-2,2]$ and add two broad negative bumps placed symmetrically away from this interval so that the resulting function has integral zero and absolute value at most one. Since its first moment also vanishes by symmetry, integrating twice from $-\infty$ gives the desired $W$. We then set
\begin{equation}\label{profile}
    H_a(x,y):=y+W(y+d_a(x))-W(y-d_a(x)),\qquad H_*:=H_{a_*}.
\end{equation}
Since $1<v_0<2$, we have $|d_a|\le1/2$. Hence, for $|y|\le1$, both arguments of $W$ lie in $[-2,2]$, where $W(y)=W(0)+y^2/2$, and we recover $H_a(x,y)=a(x)y$. In particular, the flow of $H_*$ fixes every point of $I\times[-1,1]$ and has angular speed $v_0$ over $J_0$ in this strip. Moreover, we can take $B$ large enough that both $W(y+d_a(x))$ and $W(y-d_a(x))$ vanish for $|y|\ge B-3$, uniformly in $a$, so that $H_a(x,y)=y$ there.

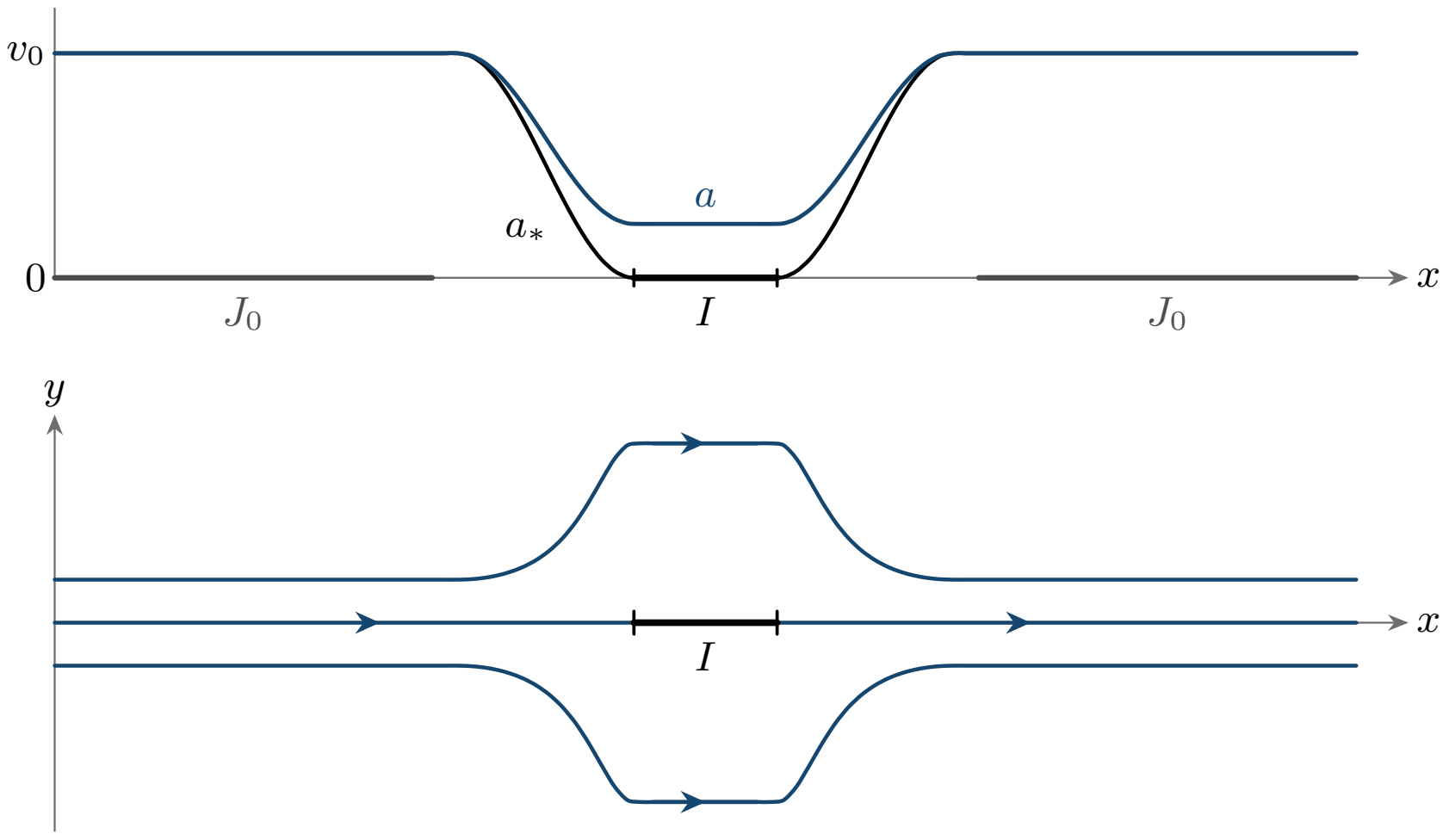
\begin{figure}[htbp]
\centering
\begin{tikzpicture}[proof picture,
  declare function={
    profile(\x)=sin(90*min(1,max(0,(abs(\x)-.55)/1.35)))^2;
    speed(\x)=.36+1.14*profile(\x);
  },
  curve/.style={
    domain=-5:5,samples=101,smooth,variable=\u
  },
  transit/.style={
    black,line width=1.45pt
  }]

  \newcommand{\marktransit}{%
    \draw[transit]
      (-.55,0) -- (.55,0)
      node[midway,below=2pt] {$I$};

    \foreach \b in {-.55,.55}
      \draw[black,line width=.7pt]
        (\b,-.055) -- (\b,.055);
  }

  \begin{scope}[yshift=2.65cm,y=1.15cm]

    \draw[auxiliary,->]
      (-5,0) -- (5.4,0) node[right,black] {$x$};
    \draw[auxiliary] (-5,0) -- (-5,1.8);

    \node[left] at (-5,1.5) {$v_0$};
    \node[left] at (-5,0) {$0$};

    \draw[line width=.85pt,curve]
      plot (\u,{1.5*profile(\u)});

    \draw[orbitink,line width=.9pt,curve]
      plot (\u,{speed(\u)});

    \node[above=2pt,orbitink] at (0,.36) {$a$};
    \node[below left] at (-1.15,.45) {$a_*$};

    \marktransit

    \foreach \d in {-1,1}
      \draw[black!70,line width=1.2pt]
        ({5*\d},0) -- ({2.1*\d},0)
        node[midway,below=2pt] {$J_0$};

  \end{scope}

  \begin{scope}[y=1.6cm]

    \draw[auxiliary,->]
      (-5,-1) -- (-5,1) node[above,black] {$y$};
    \draw[auxiliary,->]
      (-5,0) -- (5.4,0) node[right,black] {$x$};

    \draw[orbitink,line width=.85pt,marked path=.5]
      (-5,0) -- (0,0);
    \draw[orbitink,line width=.85pt,marked path=.5]
      (0,0) -- (5,0);

    \marktransit

    \foreach \level in {-.31,.31}{

      \draw[orbitink,line width=.85pt,curve]
        plot (\u,{\level/speed(\u)});

      \draw[orbitink,line width=.85pt,marked path=.5]
        (-.4,{\level/.36}) -- (.4,{\level/.36});

    }

  \end{scope}

\end{tikzpicture}
\caption{The reference angular speed $a_*$ and a positive
perturbation $a$ (top, schematic), together with three trajectories
of $H_a$ near the central circle (bottom).}
\label{fig:reference-motion}
\end{figure}

The bound on $W''$ ensures that whenever $a>0$, the angular speed is positive throughout the cylinder. Indeed,
\[
  (H_a)_y=1+W'(y+d_a)-W'(y-d_a)
  \ge1-2|d_a|=1-|a(x)-1|>0.
\]
Thus, each energy level $H_a(x,y)=E$ is the graph of a smooth function $y=Y_a(x,E)$, given by $y=E/a(x)$ in the region $|y|\le1$. Notice that, in this region and at a fixed nonzero energy, the slower the angular motion, the farther the trajectory is from the central circle (Figure~\ref{fig:reference-motion}). We will exploit this observation to separate trajectories of different energies during the transit through $I$.

To complete the choice of $P_*$, we have to write the time-one map of $H_*$ in the form~\eqref{cylmap}. Recall that $H_*=y$ for $|y|\ge B-2$, so on both ends the flow makes exactly one turn in time one. Passing to rotating coordinates, we can make the Hamiltonian vanish there. More precisely, writing $R_v(s,p):=(s+v,p)$, take $P_*=(0,K_*)$ with
\begin{equation}\label{referenceK}
    K_*(u,s,p):=H_*(s+u,p)-p,\qquad
    \Phi_{K_*}^u=R_{-u}\circ\Phi_{H_*}^u.
\end{equation}
Since $K_*$ vanishes for $|p|\ge B-2$ and $R_1=\Id$, we have
$P_*\in\mathcal P$ and $F_{P_*}=\Phi_{H_*}^1$. In particular,
$F_{P_*}$ fixes every point of $I\times[-1,1]$, so that
$(1/2,0)\in R_0$ is a fixed point, as required in
Lemma~\ref{transit}.

The same feature of the reference motion that provides this
fixed point will allow us to produce arbitrarily long transit
times through $I$. Indeed, for $a>0$, the time needed by a
trajectory of $H_a$ on the central circle $y=0$ to cross $I$
is
\[
    \int_I\frac{dx}{a(x)},
\]
which tends to infinity as $a$ approaches $a_*$ uniformly.

\subsection{Prescribing a Hamiltonian motion}\label{prescribing}

We have seen that replacing $a_*$ by a nearby strictly
positive angular speed $a$ allows us to produce arbitrarily
long transit times through $I$. Our next goal is to perturb
$H_a$ so that, as $x$ crosses a subinterval of $I$, the
phase $s$ and the rescaled energy $p$ follow a prescribed
Hamiltonian motion. We shall also see why controlling the
derivatives of this perturbation requires some care.

Since we are interested in following trajectories from one section $x=\mathrm{const}$ to another and $\dot x>0$, to prescribe this motion it is convenient to use $x$ itself as the time variable. Recall that the vector field in~\eqref{phys} is determined
by a Hamiltonian $H(t,x,y)$ and an additional vertical drift
$f(x)$ supported in $I$. We shall construct $H$ by perturbing
$H_a$. Since $\dot x=H_y>0$, we can use $x$ itself as the
time variable to prescribe the desired motion. We denote differentiation with respect to $x$ by a prime. Recall that $y=Y(t,x,E)$ is defined by $H(t,x,Y(t,x,E))=E$. In the coordinates $(t,E)$ the equations of motion~\eqref{phys} become
\begin{equation}\label{inversefield}
          t'=Y_E\,,\qquad E'=-Y_t+f\,.
\end{equation}
Indeed, along a trajectory of~\eqref{phys} we have $\dot E=H_t+H_y f$. Dividing $\dot t$ and $\dot E$ by $\dot x=H_y$ and using the identities $Y_E=1/H_y$ and $Y_t=-H_t/H_y$ gives~\eqref{inversefield}.

To see how to construct $H$, observe that, when $f=0$,
equations~\eqref{inversefield} are Hamilton's equations
in the variables $(t,E)$, with $Y$ playing the role of
the Hamiltonian and $x$ that of time. We can therefore
proceed in reverse, first choosing $Y$ to produce the
desired motion and then recovering $H$ by solving
$y=Y(t,x,E)$ for $E$.

Let us apply this procedure on a subinterval of $I$.
Given a time-dependent Hamiltonian $L(u,s,p)$, we want
the transit map across this subinterval, expressed in the
coordinates $(s,p)$, to be $\Phi_L^1$. Denoting by $z=Y_a(x,E)$ the height of the unperturbed energy graph, we introduce a vertical displacement $\Delta$ by setting
\begin{equation}\label{delta}
        y=z+\Delta(t,x,z),\qquad H(t,x,y)=H_a(x,z).
\end{equation}
If $\Delta$ is compactly supported in $z$ and $1+\Delta_z>0$, the first equality defines a change of coordinates and the second one gives a smooth Hamiltonian $H$ with $H_y>0$. Substituting $Y=Y_a+\Delta(t,x,Y_a)$ in~\eqref{inversefield} and recalling that $s=t-\Theta(x)$, we obtain
\begin{equation}\label{spatial}
        s'=\frac{1+\Delta_z}{(H_a)_z}-\frac1a,\qquad
        E'=f-\Delta_t.
\end{equation}
For $|E|<a(x)$ we have $z=E/a(x)$, so the first equation reduces to $s'=\Delta_z/a$.

We can now choose $\Delta$ so as to obtain Hamilton's equations for $L$. Take a nonnegative smooth function $\rho$ of integral one supported in the interior of the subinterval, and let $u(x)$ be its primitive vanishing at the left endpoint. In this way, as $x$ traverses the subinterval, the time $u$ of the prescribed Hamiltonian motion runs from zero to one. Set
\begin{equation}\label{motion}
    \Delta(t,x,z)=\e\rho(x)L\bigl(u(x),t-\Theta(x),a(x)z/\e\bigr),
    \qquad f=0.
\end{equation}
As long as $|E|<a(x)$ we have $p=az/\e$. Differentiating
\eqref{motion} and using~\eqref{spatial}, we get
\[
          s'=\rho(x)L_p(u,s,p),\qquad
          p'=-\rho(x)L_s(u,s,p).
\]
Since $u'=\rho$, these are precisely Hamilton's equations for $L$ with the change of time $u=u(x)$. Thus, for trajectories remaining in this region, the map across the subinterval is $\Phi_L^1$.

At first sight, taking $L=K$ in~\eqref{motion} would allow us to realize the entire Hamiltonian part of the desired transit in a single step. However, recall that we also need the perturbation $\Delta$ to be small in the original coordinates $(t,x,z)$. The factor $\e$ makes $\Delta$ small in $C^0$, but the same need not hold for its derivatives. For instance, even if $a$ is constant on the subinterval, differentiating first in $z$ and then in $x$ gives, among other terms,
\[
    \e\rho\,\frac{a}{\e}
    \left(-\frac1a\right)L_{sp}=-\rho L_{sp}.
\]
The two factors arising from the rescaling of the energy and the change of phase cancel the small factor $\e$, regardless of our choice of the angular speed.

This difficulty disappears for Hamiltonians depending on only one of the two coordinates, since the mixed derivative $L_{sp}$ vanishes. For a horizontal shear we can choose the speed $a$ to control the derivatives of $p=az/\e$, whereas for a vertical shear we can choose it to control those of $s=t-\Theta(x)$. By performing the two motions on different subintervals we are free to make these choices independently. 

To summarize, formula~\eqref{motion} provides a way to
realize a prescribed Hamiltonian motion in the coordinates
$(s,p)$, provided that the change of coordinates~\eqref{delta}
is invertible and the trajectories remain in the region
$|E|<a(x)$. What remains is to realize $\Phi_K^1$ exactly
while keeping the perturbation arbitrarily small in the
$C^\infty$ topology. To this end, in the next subsection
we shall decompose $\Phi_K^1$ into shears and a single
small Hamiltonian correction. We shall then realize these
motions on separate subintervals of $I$ in
Section~\ref{cycles}.

\subsection{Decomposition into shears}\label{factorization}\label{exactcorrection}

Our goal is to write $\Phi_K^1$ exactly as a composition
of horizontal and vertical shears and a single small
Hamiltonian correction, with the quantitative estimates
needed in Section~\ref{cycles}.

To this end, we begin with the reference map
$\Phi_{K_*}^1=\Phi_{H_*}^1$. It is here that our particular
choice of the reference Hamiltonian $H_*$ in
Section~\ref{reference} comes into play, as it allows us to
approximate this map by compositions of rotations and shears
to arbitrarily high order. A single Hamiltonian correction
will then account for both the approximation error and the
perturbation from $K_*$ to $K$. Finally, we shall show how
to eliminate the rotations from the decomposition.

Recall from~\eqref{profile} that, writing $A:=d_{a_*}$, we have
\[
      H_*=p+H_++H_-,\qquad H_\pm(s,p):=\pm W(p\pm A(s)).
\]
The first term generates the rotations $R_v$. Since $a_*$ has mean one, the function $A$ has mean zero. Hence we can choose a smooth periodic function $U$ such that $U'=-A$. Consider the two shears
\[
    B_v(s,p):=(s,p+vA(s)),\qquad C_v(s,p):=(s+vW'(p),p),
\]
which are the time-$v$ maps of $U(s)$ and $W(p)$, respectively. To obtain the flow of $H_+$, we first translate the height by $A(s)$, apply the horizontal shear $C_v$ and undo the translation. The same argument applies to $H_-$ with the signs reversed. Indeed, $H_\pm=\pm W\circ B_{\pm1}$ and $B_{\pm1}$ is symplectic, so
\begin{equation}\label{conjugates}
          \Phi_{H_\pm}^v=B_{\pm1}^{-1}\circ C_{\pm v}\circ B_{\pm1}.
\end{equation}

We have thus expressed the flow of each of the three summands of $H_*$ in terms of rotations and shears. In general, however, these flows do not commute, so composing them for short times only gives an approximation of the flow of $H_*$. For our purposes it is essential to recover the prescribed map exactly, since even a small perturbation could destroy the periodic orbit we want to preserve. We will therefore seek an approximation of sufficiently high order that the remaining error can be corrected by a single small Hamiltonian motion of the form~\eqref{motion}.

Our strategy is to approximate $\Phi_{H_*}^1$ by dividing
the time interval $[0,1]$ into $N$ equal parts and applying
the same composition of rotations and shears on each of
them. Our first task is therefore to approximate the
short-time map $\Phi_{H_*}^v$ to arbitrarily high order
in $v$. For completeness, we recall the argument from the theory of splitting methods (see e.g.~\cite{Suzuki,Yoshida,HLW}, and \cite{BT} for approximation by shears). Given an integer $r\ge1$, we look for a finite product $S_v$ of the flows of $p,H_+,H_-$, for times proportional to $v$, such that
\begin{equation}\label{splitting}
                 S_v=\Phi_{H_*}^v+O(v^{r+1})
\end{equation}
in the smooth Taylor expansion at $v=0$. Here we use the lifts to the plane starting at the identity. For $r=1$ we may take $S_v=R_v\circ\Phi_{H_+}^v\circ\Phi_{H_-}^v$, since the three derivatives at zero add up to $X_{H_*}$.

Suppose now that $S_v=\Phi_{H_*}^v+v^{j+1}D+O(v^{j+2})$ for some $j\ge1$. Replacing $v$ by $\alpha v$ multiplies the time of the exact flow by $\alpha$ and the leading term of the error by $\alpha^{j+1}$. This allows us to cancel the latter while keeping the total time equal to $v$. More precisely, we replace $S_v$ by
\[
       S_{\alpha v}\circ S_{\gamma v}^{-1}\circ S_{\alpha v},
       \qquad 2\alpha-\gamma=1,\quad
       2\alpha^{j+1}-\gamma^{j+1}=0.
\]
For instance, take $\gamma=2^{1/(j+1)}\alpha$ and $\alpha=(2-2^{1/(j+1)})^{-1}$. The exact flows compose to $\Phi_{H_*}^v$. Since all the factors are the identity at $v=0$, the terms of order $j+1$ in the error add under composition and change sign under inversion. Their sum vanishes by the choice of $\alpha$ and $\gamma$. This improves the order by one and proves \eqref{splitting} by induction.

Taking $v=1/N$, we can now approximate $\Phi_{H_*}^1$
by $(S_{1/N})^N$. There are two errors to take into account. First, $(S_{1/N})^N$ only approximates $\Phi_{K_*}^1$. Second, the map we actually want to realize is $\Phi_K^1$ for any $K$ sufficiently close to $K_*$. Both errors can be corrected at once. More precisely, for any integer $k\ge1$ we claim that
\begin{equation}\label{exactproduct}
  \Phi_K^1=(S_{1/N})^N\circ\Phi_V^1,\qquad
  \norm{V}_{C^k}\le C_{k,r}\big(\norm{K-K_*}_{C^k}+N^{-r}\big),
\end{equation}
where the norm includes derivatives with respect to time.

To construct $V$, we compare the two motions throughout the time interval $0\le u\le1$. Recall from~\eqref{referenceK} that $R_u\circ\Phi_{K_*}^u=\Phi_{H_*}^u$. Thus, if $K=K_*$ and the approximation~\eqref{splitting} were exact, the isotopy
\[
            (S_{u/N})^{-N}\circ R_u\circ\Phi_K^u
\]
would be the constant isotopy at the identity. We take $V$ to be the Hamiltonian generating this isotopy. Since $R_1=\Id$, its time-one map gives precisely the correction in~\eqref{exactproduct}.

Let $\mathcal G_v$ be the Hamiltonian generating $S_v$ as $v$ varies. Recall that if $\phi_v$ and $\psi_v$ are generated by $F_v$ and $G_v$, respectively, then $\phi_v\circ\psi_v$ is generated by $F_v+G_v\circ\phi_v^{-1}$. Applying this formula to the product defining $S_v$, we obtain $\mathcal G_v=p$ on both ends $|p|\ge B-2$, since all the factors preserve the ends, $H_\pm$ vanish there and the rotation times add up to $v$.

Writing $S=S_{u/N}$ and $A_u=p+K(u,s-u,p)$, we have
\begin{equation}\label{correction}
  V_u=A_u\circ S^N-\frac1N\sum_{j=1}^N\mathcal G_{u/N}\circ S^j.
\end{equation}
Indeed, $R_u\circ\Phi_K^u$ is generated by $A_u$, and composing on the left with $S^{-1}$ sends a generator $F_u$ to $(F_u-N^{-1}\mathcal G_{u/N})\circ S$. Applying this observation $N$ times gives~\eqref{correction}. In particular, $V$ depends affinely on $K$ and vanishes on both ends.

To estimate $V$, notice that $A_u$ is close to $H_*$ by our choice of $K$, whereas $\mathcal G_{u/N}$ is close to $H_*$ by the splitting approximation. Moreover, $S$ almost preserves $H_*$. More precisely, by~\eqref{splitting},
\begin{equation}\label{localerrors}
  \mathcal G_v-H_*=O(v^r),\qquad
  H_*\circ S_v-H_*=O(v^{r+1}).
\end{equation}
Indeed, differentiating~\eqref{splitting} with respect to $v$ gives $X_{\mathcal G_v}-X_{H_*}=O(v^r)$, and the normalization on the ends fixes the additive constants. The second estimate follows from $H_*\circ\Phi_{H_*}^v=H_*$.

It therefore suffices to compare each term in the average in~\eqref{correction} with $H_*\circ S^N$. To estimate the effect of composing with the iterates of $S$, consider the map
\[
    \Psi_N(u,s,p):=(u,S_{u/N}(s,p)).
\]
Since $\Psi_N$ differs from the identity by $O(1/N)$ in $C^k$, the chain rule gives, for $0\le j\le N$,
\[
    \norm{F\circ\Psi_N^j}_{C^k}
    \le\left(1+\frac{C_{k,r}}N\right)^j\norm{F}_{C^k}
    \le e^{C_{k,r}}\norm{F}_{C^k}.
\]
Moreover, the remainders in~\eqref{localerrors} are smooth multiples of $v^r$ and $v^{r+1}$, so their orders in $1/N$ are preserved under differentiation with respect to $u$ when $v=u/N$. Hence, uniformly for $1\le j\le N$,
\[
 H_*\circ S^N-H_*\circ S^j
 =\sum_{\ell=j}^{N-1}(H_*\circ S-H_*)\circ S^\ell
 =O_{C^k}(N^{-r}).
\]
Replacing $H_*$ by $\mathcal G_{u/N}$ in $H_*\circ S^j$ introduces another error of order $O_{C^k}(N^{-r})$. Since $A_u-H_*=(K-K_*)(u,s-u,p)$ by~\eqref{referenceK}, the desired estimate follows from~\eqref{correction}. In particular, taking $K=K_*$ in~\eqref{exactproduct},
we obtain the desired approximation of the time-one map
$\Phi_{H_*}^1$ by $(S_{1/N})^N$, with an error of order
$N^{-r}$ in any fixed $C^k$ norm. Indeed, this follows
from the $C^{k+1}$ estimate on $V$ and the standard
continuous dependence estimates for its flow.

To complete the decomposition of $\Phi_K^1$ announced at
the beginning of this subsection, it remains to eliminate
the rotations from the product $(S_{1/N})^N$. To this end,
we move all the rotations to the left using the identity $MR_\theta=R_\theta(R_{-\theta}MR_\theta)$. Conjugating by a rotation leaves each horizontal shear unchanged and simply translates the angular argument of a vertical shear. Since the rotations add up to one full turn, they disappear from the product.

Let us summarize what we have achieved, keeping track of
the estimates needed in Section~\ref{cycles}. We have
written $\Phi_K^1$ as the time-one map of $V$ followed
by $O_r(N)$ shears. By~\eqref{conjugates}, the horizontal shears are of the form $C_\gamma$ with $|\gamma|\le C_r/N$, whereas each vertical shear is generated by a translate $\widetilde U$ of $U$ or $-U$. In particular, the vertical shears need not be small. The only Hamiltonian depending on both $s$ and $p$ is the correction $V$, which we can make sufficiently small to compensate for the large derivatives arising in~\eqref{motion}.

\subsection{Construction of the transit}\label{cycles}

Having decomposed $\Phi_K^1$ into shears and a small
Hamiltonian correction, we are now ready to construct the
flow required by Lemma~\ref{transit}. We shall realize these
motions on successive subintervals of $I$, choosing the
angular speed separately for each of them to control the
derivatives of the perturbation.

Our goal is to combine these motions with the translation
$T_c$ and the kick to realize the full transit map
\[
             D_{(\Lambda-c)\eta}\circ T_c\circ\Phi_K^1
\]
on the band $|E|\le B\e$, while ensuring that, when $c>0$, every trajectory entering $I$ with $|E_-|\ge B\e$ leaves it with strictly larger energy.

We divide $I$ into three consecutive intervals $I_1,I_2,I_3$ of fixed positive lengths. On $I_2$ we realize $\Phi_K^1$ by performing the elementary motions obtained in Section~\ref{factorization}. On $I_3$ we introduce the translation $T_c$ and the kick in~\eqref{inside}, taking advantage of the latter to ensure the escape of trajectories outside the band. We reserve $I_1$ to adjust the time needed for a full turn in $x$ so that $\Theta(1)\in\Z$.

\subsubsection{Realization of the Hamiltonian motion on $I_2$}

We begin with the construction of the motion across $I_2$. Recall that we want to realize $\Phi_K^1$ while keeping $\wh P$ arbitrarily close to $P_*$. Fix a neighborhood $\mathcal V$ of $P_*$ as in Lemma~\ref{transit}. Since the Hamiltonians are supported in a fixed compact set, we can choose $k\ge4$ so that $\wh P\in\mathcal V$ whenever $\norm{\wh K-K_*}_{C^k}$ and $\wh c$ are sufficiently small.

The first step is to choose the angular speeds at which we will perform the shears. Recall from Section~\ref{prescribing} that the difficulty in controlling the derivatives of $\Delta$ comes from the rescaling of the energy and the change of phase. The decomposition obtained in Section~\ref{factorization} allows us to deal with these two difficulties separately. For the horizontal shears we take a speed $h$, so that in the region $|z|<1$ we have $p=hz/\e$. For the vertical shears we take a larger speed $\lambda$, so that differentiating the phase with respect to $x$ gives a factor $-1/\lambda$. Taking $\e=h\lambda$, we obtain
\[
             \partial_z p=h/\e=1/\lambda,\qquad
             \partial_x s=-1/\lambda
\]
on the respective subintervals. Thus, for a fixed $\lambda$, we can decrease $h$, and hence the size of the perturbation in~\eqref{motion}, without increasing either of these factors.

More precisely, for a large integer $N$ we take
\begin{equation}\label{units}
        \lambda=N^{-k-2},\qquad h=\lambda^{k+1},\qquad
        \e=h\lambda=\lambda^{k+2}.
\end{equation}
In particular, $\e\ll h\ll\lambda\ll1$. Notice that even at the smaller speed $h$, a trajectory of energy $|E|\le B\e$ has unperturbed height $|z|\le B\e/h=B\lambda$.

The preceding choice of angular speeds exploits the fact
that each shear is generated by a Hamiltonian depending on
only one of the variables $s$ and $p$. The Hamiltonian
correction $V$ introduced in~\eqref{exactproduct}, however,
may depend on both variables. To compensate for the large
derivatives arising in~\eqref{motion}, we shall make $V$
sufficiently small by choosing the order of approximation
in~\eqref{splitting} sufficiently high. More precisely, we take $r$ sufficiently large that $N^{-r}\le\e^k$, which is possible with $r$ depending only on $k$ by~\eqref{units}, and set
\[
   \mathcal U_N:=\left\{(c,K)\in\mathcal P:
                   \norm{K-K_*}_{C^k}<N^{-r}\right\}.
\]
By~\eqref{exactproduct}, we have $\norm{V}_{C^k}\le C_{k,r}\e^k$ uniformly for $P\in\mathcal U_N$, including $c=0$.

Having chosen the angular speeds, we assign a subinterval of $I_2$ to each of the $O_r(N)$ elementary motions, starting with $\Phi_V^1$ and following it by the shears in the order in which they act. We set $f=0$ throughout $I_2$. To interpolate smoothly between the different speeds, we leave gaps between consecutive subintervals and at both ends, taking all the subintervals and gaps in $I_2$ of equal length.

On each subinterval we rescale a fixed nonnegative smooth bump to obtain a function $\rho$ of integral one supported in its interior, with primitive $u$ as in~\eqref{motion}. In the gaps we set $\Delta=0$ and interpolate monotonically between adjacent speeds using a rescaled smooth function flat at both ends, taking $a=\lambda$ near the endpoints of $I_2$. We follow the same convention on $I_3$, with $\Delta=f=0$ in the gaps.

Let us describe the change of height $\Delta$ corresponding to each of the elementary motions. Fix $0<\delta<1/2$ and a smooth cutoff $0\le\chi\le1$ supported in $(-1,1)$ and equal to one on $[-2\delta,2\delta]$.

We first realize the Hamiltonian correction $\Phi_V^1$.
Choosing the angular speed $a=\lambda$, we have
$az/\e=z/h$, so~\eqref{motion} gives
\[
     \Delta=\e\rho(x)V\bigl(u(x),s,z/h\bigr).
\]

We next realize the shears in the order prescribed by the
decomposition of Section~\ref{factorization}. The choice
of angular speed depends on whether the shear is horizontal
or vertical.

For a horizontal shear $C_\gamma$, with $|\gamma|\le C_r/N$,
the Hamiltonian $\gamma W(p)$ is independent of the phase.
We can therefore use the smaller angular speed and take
\begin{equation}\label{horizontal}
     a=h,\qquad \Delta=\e\rho(x)\gamma W(z/\lambda).
\end{equation}
The energy remains constant. For $|E|<h$ we have
$p=z/\lambda$ and $s'=\rho\gamma W'(p)$ by~\eqref{spatial},
giving the desired shear.

For a vertical shear, the Hamiltonian is a translate
$\widetilde U$ of $U$ or $-U$ and depends only on the phase.
To control the derivatives of the phase, we return to the
larger angular speed and take
\begin{equation}\label{vertical}
     a=\lambda,\qquad
     \Delta=\e\rho(x)\chi(z/\delta)\widetilde U(s).
\end{equation}
The cutoff confines the change of height to $|z|<\delta$.
Near $z=0$ the phase remains constant and
$p'=-\rho\widetilde U'(s)$, giving the desired vertical shear.

As we will check in Section~\ref{transitproof}, for trajectories entering $I$ in the prescribed band these elementary motions reproduce $\Phi_K^1$ exactly. Outside this band, however, a trajectory may reach the region where the cutoff in~\eqref{vertical} varies, in which case the corresponding motion may also change the phase. In particular, we can no longer rely on $\Phi_K^1$ to describe the motion across $I_2$. To ensure that these trajectories leave $I$ with strictly larger energy when $c>0$, we first estimate how much energy they may lose on $I_2$.

Since $E'=-\Delta_t$ and $\int\rho\dd x=1$, each vertical shear contributes at most $\e\norm{U'}_\infty$ to the variation of the energy, the correction contributes at most $\e\norm{V}_{C^1}$ and the horizontal shears preserve the energy. Adding these estimates, we obtain
\begin{equation}\label{variation}
       \operatorname{Var}_{I_2}E\le C_{k,r}N\e
\end{equation}
independently of the entrance energy. For the moment we are working with the smooth bounded system~\eqref{spatial} in $(s,E)$ for fixed $N$. In Section~\ref{transitproof} we check that the change of height is invertible, so that its solutions indeed give trajectories of~\eqref{phys}.

This completes the construction on $I_2$. We have prescribed
the elementary motions needed to realize $\Phi_K^1$ in the
desired band and obtained a uniform bound on the possible
loss of energy outside it. This bound will guide our choice
of the kicks on $I_3$.

\subsubsection{Completing the transit and ensuring escape on $I_3$}

We now turn to the construction on $I_3$. For trajectories entering $I$ in the prescribed band, it remains to complete the map~\eqref{inside} by applying the translation $T_c$ followed by the kick $D_{(\Lambda-c)\eta}$. For trajectories outside this band, we want to compensate for the possible loss of energy on $I_2$ and ensure a strictly positive net gain whenever $c>0$.

In view of~\eqref{variation}, a single kick of order $N^2\e$ in the energy would suffice to compensate for this loss. The difficulty is that we can only guarantee a kick of this magnitude when the phase belongs to the semicircle $[-1/4,1/4]$, where $\eta\ge\eta_0$. The idea is to give two consecutive kicks separated by a delay of half a period. Since at least one of the two opposite phases $s$ and $s+1/2$ belongs to this semicircle, one of the kicks will have the desired effect regardless of the initial phase.

Introducing the same delay for all trajectories would, however, change the map we want to realize in the prescribed band. Recall from Section~\ref{reference} that near the central circle $z=E/a$. By varying the angular speed we can therefore bring trajectories of different energies into a fixed range of heights while keeping those in the prescribed band close to $z=0$ (Figure~\ref{fig:reference-motion}). We introduce the delay only in this range of heights and vary the speed from one delay to the next so that every trajectory outside the band that may have lost energy on $I_2$ encounters at least one half-period delay.

More precisely, we alternate $M+1$ kicks with $M$ delays, doubling the angular speed from one delay to the next, starting at $h$. We take $M$ to be the least integer such that $2^M h\ge\lambda$ and set $\Lambda=(M+1)N^2$. Notice that $M\le N$ for large $N$, since $\lambda/h=N^{k(k+2)}$.

Let us first determine the size of each kick. Recall that
for trajectories entering $I$ in the prescribed band we
want the combined effect of the $M+1$ kicks to produce
the following displacement in the $p$ coordinate:
\begin{equation}\label{mean}
   c+(\Lambda-c)\eta(s)=\Lambda-(\Lambda-c)(1-\eta(s)).
\end{equation}
The advantage of writing the displacement in this way is
that its mean $\Lambda$ is independent of $c$, so we can
use the same vertical drift $f$ for every $P$. The remaining
term has mean zero and can therefore be obtained by
differentiating a periodic function.

More precisely, choose a periodic function $g$ with
$g'=1-\eta$. Distributing the displacement~\eqref{mean}
equally among the $M+1$ kicks, on each of them we take
$a=\lambda$ and set
\begin{equation}\label{increment}
    \Delta=N^2\e\rho(x)(1-c/\Lambda)\chi(z)g(s),
    \qquad f=N^2\e\rho(x).
\end{equation}
By~\eqref{spatial}, the energy satisfies
\begin{equation}\label{increase}
    E'=N^2\e\rho(x)\big[1-(1-c/\Lambda)\chi(z)(1-\eta(s))\big]
        \ge N^2\e\rho(x)c/\Lambda.
\end{equation}
Thus the kicks together increase the energy by at least
$c\e$, regardless of their phases. If $|E|\le2\delta\lambda$
throughout a kick, then $\chi=1$, the phase is constant and
$p$ increases by $N^2[c/\Lambda+(1-c/\Lambda)\eta(s)]$.
When all the kicks take place under these conditions and
at the same phase, their contributions add up
to~\eqref{mean}.

We now introduce the delays between consecutive kicks.
Their purpose is to leave the phase unchanged for trajectories
in the prescribed band, while ensuring that trajectories
that may have lost energy on $I_2$ encounter two consecutive
kicks at opposite phases. To achieve this, we need a motion
that preserves the energy and changes the phase by half a
turn only in a suitable range of heights.

Choose a smooth function $\ell$ compactly supported in
$\{0<|z|<1\}$ and equal to $z/2$ in a neighborhood of
$\{\delta\le |z|\le 2\delta\}$. During a delay with angular
speed $d$ we set
\begin{equation}\label{delay}
          a=d,\qquad \Delta=\rho(x)d\,\ell(z),\qquad f=0.
\end{equation}
The energy remains constant and, for $|E|<d$,
equation~\eqref{spatial} gives $s'=\rho(x)\ell'(E/d)$.
Thus the delay has no effect near $z=0$ and adds exactly
$1/2$ to the phase whenever $E/d$ lies in the region
where $\ell'=1/2$.

We can now explain the choice of the angular speeds during the delays. As we will see in Section~\ref{transitproof}, the only entrance energies outside the prescribed band for which a net loss of energy on $I_2$ is possible satisfy $\delta h<|E_-|<\delta\lambda$. For each such energy we would like to find a speed $d$ for which $\delta\le |E_-|/d<2\delta$. Since the endpoints of this interval differ by a factor of two, it suffices to take
\begin{equation}\label{dyadic}
       d_j=2^j h,\qquad 0\le j<M.
\end{equation}
Indeed, by the choice of $M$, the intervals $[\delta d_j,2\delta d_j)$ cover $[\delta h,\delta\lambda)$ (Figure~\ref{fig:sweep}). Taking $\ell(z)=z/2$ on a neighborhood of the prescribed range of heights allows for the small variation of the energy before the trajectory reaches the corresponding delay.

This completes the construction on $I_3$. We have chosen
the kicks and delays so as to complete the prescribed transit
map in the band and ensure a net gain of energy outside it
when $c>0$. It remains to adjust the angular speed on $I_1$
so that the phase $s$ is well defined on the $x$-circle.

\subsubsection{Adjustment of the angular speed on $I_1$}

Recall that we have reserved $I_1$ to ensure that the time $\Theta(1)$ needed for a full turn in $x$ is an integer. We can now make this adjustment, since the time spent on the rest of the circle will be determined once we choose the speed outside $I$.

We set $\Delta=f=0$ on $I_1$ and outside $I$. Outside $I$ we take $a=a_*+\lambda\zeta$, where $0\le\zeta\le1$ is a fixed smooth cutoff equal to one near $I$ and supported in $\{a_*<1/2\}$. Thus $\lambda\le a\le v_0$ outside $I$ for large $N$ and $a=v_0$ on $J_0$. For the moment we take $a=\lambda$ on $I_1$. This gives a smooth extension since $a_*$ is flat at the endpoints of $I$.

Denote by $\widetilde a$ the angular speed constructed so far and let $T=\int_0^1\dd x/\widetilde a(x)$. We only need to increase the time spent on $I_1$ by $\lceil T\rceil-T$. For a nonnegative smooth function $\xi$ of integral one supported in its interior, set
\[
       \frac1{a(x)}=\frac1{\widetilde a(x)}+b\,\xi(x)\,,
       \qquad b:=\lceil T\rceil-T\in[0,1)\,.
\]
Then $\Theta(1)=\lceil T\rceil$. On $I_1$ we have $a=\lambda/(1+\lambda b\xi)=\lambda+O_{C^k}(\lambda^2)$, so $h\le a\le\lambda$ throughout $I$ for large $N$. We use this final speed in the definition of $s$. Notice that the adjustment simply translates the phase on $I_2$ and $I_3$ by the constant $-b$ and is independent of $P$.

We have now specified the angular speed $a$, the vertical
displacement $\Delta$ and the drift $f$ on the whole cylinder.
It remains to verify that these choices define a sufficiently
small perturbation of the reference motion and that the
resulting flow satisfies all the requirements of
Lemma~\ref{transit}.

\subsection{Proof of Lemma~\ref{transit}}\label{transitproof}

We are now ready to prove Lemma~\ref{transit}. Having prescribed the motion across each of the three intervals $I_1,I_2,I_3$, we first check that the resulting perturbation defines a Hamiltonian arbitrarily close to $H_*$. We will then follow the trajectories across $I$ to verify that we obtain the desired dynamics both inside and outside the prescribed band. Finally, we will return to the section $\St$ to complete the construction of the map $\mathcal R$.

\subsubsection{{Estimates for the perturbation}}
Recall that our choice of angular speeds in Section~\ref{cycles} was motivated by the need to control the derivatives of the change of height $\Delta$. Let us check that these choices indeed make the perturbation small in $C^k$, uniformly for $P\in\mathcal U_N$.

Since $I_2$ contains $O_r(N)$ elementary motions and $M\le N$, all the subintervals and gaps in $I_2$ and $I_3$ have length at least $c_r/N$ for some $c_r>0$. Hence each differentiation of a rescaled cutoff introduces a factor of order at most $N$. In particular, since $\rho$ has integral one, we have $\norm{\rho^{(i)}}_\infty\le C_{i,r}N^{i+1}$. Recalling that we interpolate between speeds at most $\lambda$ inside $I$ and using~\eqref{increment}, we obtain
\[
    \norm{a-a_*}_{C^k}\le C_{k,r}N^k\lambda,\qquad
    \norm{f}_{C^k}\le C_{k,r}N^{k+3}\e.
\]

In estimating $\Delta$, we can take a common factor $C_{k,r}N^{k+1}$ to account for $\rho$ and the derivatives of $\rho$ and $u$, since $u'=\rho$. It remains to estimate the factors arising from the rescaling of the energy and the change of phase.

For the horizontal shears, differentiating $W(z/\lambda)$ in~\eqref{horizontal} introduces a factor $1/\lambda$. The same factor appears when differentiating the phase with respect to $x$ in the vertical shears and the kicks, whereas the cutoffs in $z$ are fixed. Thus, apart from the common factor above, the contribution of the shears and kicks is bounded by $C_rN^2\e\lambda^{-k}$. In the correction we have $V(u,s,z/h)$, so each derivative may introduce a factor as large as $1/h$. This is where we use the estimate $\norm{V}_{C^k}\le C_{k,r}\e^k$, which gives a bound $C_{k,r}\e^{k+1}h^{-k}$. Finally, for the delays it suffices to recall that $d_j\le\lambda$ in~\eqref{delay}. Since the supports of the different perturbations are disjoint, we can take the maximum of these bounds and obtain
\begin{equation}\label{estimates}
 \norm{a-a_*}_{C^k}+\norm{\Delta}_{C^k}+\norm{f}_{C^k}
 \le C_{k,r}N^{k+1}
 \big(\lambda+N^2\e\lambda^{-k}+\e^{k+1}h^{-k}\big)=O_{k,r}(N^{-1}).
\end{equation}
Indeed, by~\eqref{units} the last two terms in parentheses are $N^2\lambda^2$ and $\lambda^{2k+2}$.

By the choice of the cutoffs and the supports of $W$ and $V$, all changes of height are supported in $|z|<1$ for large $N$. Moreover, by~\eqref{estimates} we have $1+\Delta_z>1/2$, so the change of height~\eqref{delta} is invertible and its inverse tends to the identity in $C^k$. It follows from~\eqref{profile} and~\eqref{delta} that $H\to H_*$ in $C^k$. Furthermore,
\[
       H_y=\frac{(H_a)_z}{1+\Delta_z}>0,
\]
since $(H_a)_z\ge\min\{h,2-v_0\}>0$. This justifies the use of $x$ as the time variable throughout the construction.

\subsubsection{{Realization of the prescribed transit}}
We now turn to the proof of properties~\textup{(ii)}
and~\textup{(iii)} of Lemma~\ref{transit}. Recall that the elementary motions introduced in Section~\ref{cycles} act as prescribed only in certain regions of the cylinder. To determine which of these regions a trajectory visits, we first estimate how much its energy can vary during the whole transit.

By~\eqref{variation}, the variation of the energy on $I_2$ is at most $C_{k,r}N\e$. On $I_3$ each kick increases the energy by at most $CN^2\e$ by~\eqref{increase}, whereas the delays preserve it. Since $M\le N$, we obtain, for every entrance energy,
\begin{equation}\label{total}
    |E-E_-|\le\operatorname{Var}_I E\le C_{k,r}N^3\e=o(h)
             \qquad\text{throughout }I,
\end{equation}
since $N^3\e/h=N^3\lambda\to0$. In particular, the variation of the energy is small even compared with the smallest angular speed used in the construction. Take $N$ large enough that also
\[
      B\e<\delta h,\qquad (\Lambda-1)\eta_0>2B,\qquad
      \frac{|I|}{2\lambda}>1.
\]

Let us first check that we realize $\Phi_K^1$ on $I_2$. It will be useful in the proof of~\eqref{escape} to establish this for all entrance energies satisfying $|E_-|\le\delta h$, a larger range than the one required in~\eqref{inside}. For such energies, by~\eqref{total} we have $|E|<2\delta h$ throughout $I$. Hence $|z|=|E|/a<2\delta<1$, and at speed $\lambda$ we even have $|z|\le2\delta h/\lambda=o(1)$. In particular, the cutoff in~\eqref{vertical} equals one. Thus all the elementary motions act exactly as prescribed, while $I_1$ and the gaps in $I_2$ preserve $(s,p)$. By~\eqref{exactproduct}, the map up to the end of $I_2$ is $\Phi_K^1$.

Suppose now that $|E_-|\le B\e$. In this case we have the sharper estimate $|E|\le B\e+o(h)=o(h)$, so $|z|=o(1)$ throughout $I$. Recall that the delays on $I_3$ are supported away from $z=0$. Hence none of them affects these trajectories and all the kicks take place at the same phase. Adding their contributions as in~\eqref{mean}, we obtain the desired transit map
\[
         (s_+,p_+)=D_{(\Lambda-c)\eta}\circ T_c\circ
                       \Phi_K^1(s_-,p_-).
\]

Moreover, $|y|\le |z|+\norm{\Delta}_\infty=o(1)$ by~\eqref{estimates}, and since
\[
             \frac{dt}{dx}=\frac{1+\Delta_z}{a}
                         \ge\frac1{2\lambda},
\]
the time needed to cross $I$ is at least $|I|/(2\lambda)>1$. Outside $I$ we have $H=H_a$ and, for $|E|\le B\e$, $|E|/a\le B\lambda<1$. Thus $Y=E/a$ there, proving properties \textup{(ii)} and \textup{(iii)} of the lemma.

\subsubsection{{Escape of trajectories outside the band}}
To establish property~\textup{(iv)}, suppose that $c>0$
and $|E_-|\ge B\e$. Our aim is to show that the trajectory
leaves $I$ with strictly larger energy. Recall from~\eqref{increase} that the kicks on $I_3$ together increase the energy by at least $c\e$, regardless of their phases. Thus, it suffices to consider trajectories that lose energy while crossing $I_2$.

For $B\e\le|E_-|\le\delta h$ we have just seen that the map up to the end of $I_2$ is $\Phi_K^1$. Since $\Phi_K^1$ fixes every point with $|p|\ge B$, there is no net loss of energy in this range.

For $|E_-|\ge\delta\lambda$, the energy remains constant up to the first kick. Indeed, the horizontal shears preserve the energy, and the correction is supported in $|z|<Bh$, where $|E|=\lambda|z|<B\e$. During each vertical shear we have $a=\lambda$, so by monotonicity of $H_a$ in $z$, at $E=E_-$ we have $|z|\ge\delta$. Hence $\chi(z/\delta)=0$ and $E'=0$ there for every phase. The claim follows by uniqueness of solutions of~\eqref{spatial}, including at the threshold.

It remains to consider the intermediate range of energies
\[
                 \delta h<|E_-|<\delta\lambda.
\]
It is precisely for these trajectories that we introduced the delays on $I_3$. Recall that our aim is to find two consecutive kicks at opposite phases, so that at least one of them compensates for the possible loss of energy on $I_2$.

By the choice of speeds in~\eqref{dyadic}, there exists a delay with speed $d_j$ such that
\[
   \delta\le\frac{|E_-|}{d_j}<2\delta.
\]
Although the energy may have changed by the time the trajectory reaches this delay, by~\eqref{total} we have
\[
   \frac{|E-E_-|}{d_j}\le\frac{|E-E_-|}{h}=o(1).
\]
Thus $|E|/d_j\le2\delta+o(1)<1$ and, for large $N$, the height $z=E/d_j$ lies in the neighborhood of $\{\delta\le|z|\le2\delta\}$ where $\ell(z)=z/2$. By~\eqref{delay}, the phase therefore increases by exactly half a turn.

\begin{figure}[htbp]
\centering
\begin{tikzpicture}[proof picture]
  \begin{scope}[x=.95cm]
    \fill[orbitink!9] (0,1.64) rectangle (7.5,2.16);
    \foreach \y/\lab in {1.64/{\tfrac{|E_-|}{2\delta}},2.16/{\tfrac{|E_-|}{\delta}}}{
      \draw[guide] (0,\y) -- (7.5,\y);
      \node[left=2pt] at (0,\y) {$\lab$};
    }
    \draw[auxiliary,->] (0,0) -- (7.85,0) node[right,black] {$x$};
    \draw[auxiliary,->] (0,0) -- (0,3.88) node[above,black] {$a$};
    \node[left=2pt] at (0,3.46) {$\lambda$};
    \node[left=2pt] at (0,.34) {$h$};
    \draw[guide] (0,.34) -- (.88,.34);

    \draw[orbitink,line width=.9pt] (0,3.46) -- (.61,3.46);
    \foreach \j in {1,...,6}{
      \pgfmathsetmacro{\y}{.34+.52*(\j-1)}
      \draw[orbitink,line width=.9pt]
        (\j-.39,3.46)
        .. controls (\j-.23,3.46) and (\j-.28,\y) .. (\j-.12,\y)
        -- (\j+.12,\y)
        .. controls (\j+.28,\y) and (\j+.23,3.46) .. (\j+.39,3.46)
        -- (\j+.61,3.46);
    }
    \draw[orbitink,line width=.9pt] (6.61,3.46) -- (7.5,3.46);
    \foreach \x in {3.5,4.5}
      \draw[sectionink,line width=1.8pt] (\x-.11,3.46) -- (\x+.11,3.46);
    \fill[sectionink] (4,1.9) circle (2pt);
  \end{scope}

  \begin{scope}[shift={(12.7,0)},x=5.55cm]
    \fill[orbitink!8] (-.25,0) rectangle (.25,3.46);
    \node[orbitink,above=2pt] at (0,3.46) {$\eta\ge\eta_0$};
    \draw[auxiliary,->] (-.65,0) -- (.35,0) node[right,black] {$s$};
    \draw[auxiliary,->] (-.65,0) -- (-.65,3.88) node[above,black] {$E$};
    \draw[guide] (-.5,0) -- (-.5,1.9);
    \node[below=2pt] at (-.5,0) {$-\tfrac12$};
    \node[below=2pt] at (0,0) {$0$};

    \draw[orbitink,line width=.95pt,->] (-.5,.35) -- (-.5,.91);
    \fill[orbitink] (-.5,.35) circle (1.85pt);

    \draw[sectionink,line width=.95pt,->] (-.5,1.62) -- (-.5,1.9);
    \draw[sectionink,line width=.95pt,marked path=.54] (-.5,1.9) -- (0,1.9);
    \draw[sectionink,line width=.95pt,marked path=.55] (0,1.9) -- (0,3.19);
    \foreach \x/\y in {-.5/1.62,0/1.9,0/3.19}
      \fill[sectionink] (\x,\y) circle (1.85pt);
  \end{scope}
\end{tikzpicture}
\caption{The angular speed $a$ is shown on a logarithmic scale. Both trajectories reach the first marked kick at phase $-1/2$. Only the trajectory of intermediate energy undergoes the half-period delay and reaches the second kick at phase $0$.}
\label{fig:sweep}
\end{figure}
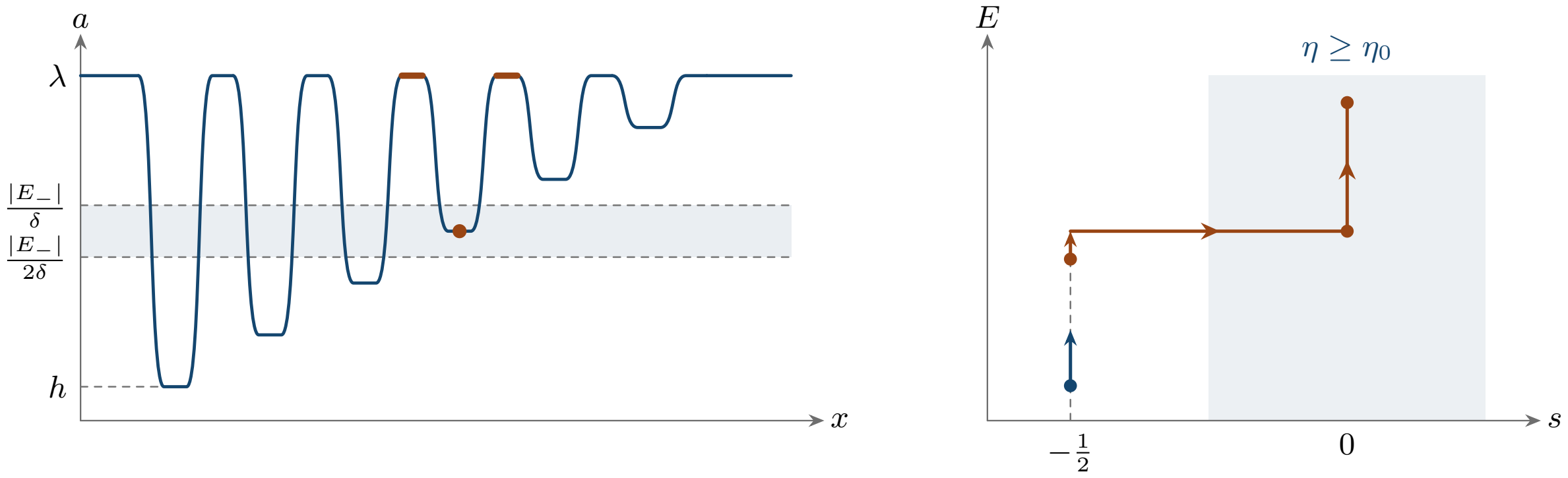

The two adjacent gaps preserve the phase, since $a\ge d_j$ there and $|E|<d_j$. So do the two neighboring kicks, since $|E|/\lambda\le\delta+o(1)<2\delta$ and hence $\chi=1$ throughout both of them. The two kicks thus take place at opposite phases (Figure~\ref{fig:sweep}).

At least one of these two phases belongs to $[-1/4,1/4]$ modulo one, where $\eta\ge\eta_0$. Since the remaining kicks are nonnegative, combining~\eqref{increase} and~\eqref{variation} gives
\[
      E_+-E_-\ge N^2\e(1-c/\Lambda)\eta_0-C_{k,r}N\e>0
\]
for large $N$, proving~\eqref{escape}. Notice that all trajectories encounter the same sequence of delays. The entrance energy only determines which pair of consecutive kicks we use in the argument.

\subsubsection{{The return map to $\St$ and the construction of $\mathcal R$}}
We have established all the required properties of the transit through $I$. It remains to check that the return map to $\St$ is of the form~\eqref{cylmap} and that the corresponding pair $\wh P$ can be made arbitrarily close to $P_*$.

As in Section~\ref{reference}, we pass to moving coordinates, now taking into account the drift $f$. The vector field $(1,f(x))$ has area-preserving flow
\[
    Q_t(x,y)=\left(x+t,y+\int_0^t f(x+w)\dd w\right).
\]
Subtracting this vector field from $(H_y,-H_x+f)$ gives $X_{H-y}$, so in the coordinates given by $Q_t^{-1}$ the Hamiltonian is
\[
             \wh K(t,\cdot)=(H(t,\cdot)-y)\circ Q_t.
\]
Since $f$ is periodic, the time-one map $Q_1$ is the vertical translation by
\begin{equation}\label{newflux}
        \wh c=\int_\T f(x)\dd x=(M+1)N^2\e=\Lambda\e.
\end{equation}
Thus the return map to $\St$ is $F_{\wh P}=T_{\wh c}\circ\Phi_{\wh K}^1$, as required in \textup{(i)}. Since $M\le N$, we have $\wh c=O(N^3\e)$, which tends to zero as $N$ tends to infinity. Moreover, $\wh c$ is independent of $P$ and positive even when $c=0$.

Since $\Delta$ is supported in $|z|<1$ and $H_a(x,z)=z$ for $|z|\ge B-3$, we have $H=y$ for $|y|\ge B-3$. For $0\le t\le1$, the map $Q_t$ changes the height by at most $\wh c<1$, so $\wh K$ vanishes for $|y|\ge B-2$. Furthermore, by~\eqref{estimates}, $Q_t$ converges in $C^k$ to the rotation $(x,y)\mapsto(x+t,y)$, including derivatives with respect to $t$. Recalling that $H\to H_*$ in $C^k$, we obtain
\[
    \wh K(t,x,y)\longrightarrow H_*(x+t,y)-y=K_*(t,x,y)
\]
in $C^k$, uniformly for $P\in\mathcal U_N$.

We can therefore fix $N$ sufficiently large that $\wh P\in\mathcal V$ for every $P\in\mathcal U_N$ and take $\mathcal U=\mathcal U_N$. Finally, the only terms in the construction that depend on $P$ are the correction~\eqref{correction} and the coefficient $1-c/\Lambda$ in~\eqref{increment}. Since the correction depends affinely and continuously on $K$
and composition and inversion in~\eqref{delta} are continuous
in the smooth topology, the pair $\wh P$ depends continuously
on $P$. Thus the map 
$$\mathcal R:\mathcal U\to\mathcal V$$
defined by $\mathcal R(P):=\wh P$ is continuous, as required. We have thus achieved the two goals that motivated the
introduction of the transverse sections $\St$ and $\Sx$
in Section~\ref{inverse}. We have prescribed the transit
through $I$ exactly, while keeping the return map to $\St$
arbitrarily close to the reference map $F_{P_*}$.

This proves Lemma~\ref{transit} and thereby completes the
proof of Proposition~\ref{cylinder}, the last remaining
step in the proof of Theorem~\ref{ham}.

\section{Trapped Reeb orbits on product sutured manifolds}\label{contact}
Colin and Honda~\cite[Problem~4.8]{CH} and Colin, Ghiggini and Honda~\cite[Question~6.2]{CGH}
ask whether the absence of periodic Reeb orbits on a product sutured manifold
rules out trapped orbits. For a planar base the answer is yes~\cite[Theorem~6.1]{CGH}. We show that the answer is no as soon as the base has positive genus, by
constructing an aperiodic Reeb flow with uncountably many
trapped trajectories. Our forms are adapted in the sense
of~\cite[Definition~3.12]{CH}, since they agree with the product form near the
entire boundary. For higher-dimensional traps see~\cite{GRZ}.

Let us consider the lower half of the plug $P_+ = \Sigma \times [-H_0, H_0]$, as constructed in Sections \ref{trapping} and \ref{tube}, where $\Sigma = \T^2\setminus D$ is a punctured torus, with coordinates $(s, x) \in \Sigma$ and $y \in [-H_0, H_0]$. Endow $P_+$ with the vector field $X_+ = \Psi_+^*(\rho^{-1}Y)$, where $\Psi_+$ is the diffeomorphism of (\ref{eq:psi+}), and consider the area form $\omega_\Sigma = \rho(s, x) ds \wedge dx$ on $\Sigma$. Consider a primitive $\lambda_\Sigma$ for $\omega_\Sigma$ that is positive on \(\partial\Sigma\) with its boundary orientation, i.e.\ a one-form in $\Sigma$ such that $d\lambda_\Sigma = \omega_\Sigma$ and $\lambda_\Sigma > 0$ on $\partial\Sigma$.

In this situation, the form $\alpha_\Sigma = \lambda_\Sigma + dy$ is a contact form on $P_+$. In general, recall that, given a contact form $\alpha$, its Reeb field is the only vector field $R$ satisfying $\iota_R d\alpha = 0$ and $\alpha(R) = 1$.

\begin{proposition}\label{prop:reeb-plug}
    For every $\varepsilon>0$ and any $\eta > 0$ there is a smooth positive function $f: P_+ \to \R_{>0}$ with
\[
  \supp(f-1)\subseteq\operatorname{int} \Sigma \times (-\eta, \eta),\quad \textrm{and} \quad \norm{f-1}_\infty<\varepsilon,
\]
such that $f\alpha_\Sigma$ has no periodic Reeb orbit, yet uncountably many trajectories from $y=-H_0$ never reach $y=H_0$.
\end{proposition}

\begin{proof}
Write $\mathcal{L}:=L\circ\Psi_+$ and recall the angular function
$t=t(s,x,y)$ introduced in Section~\ref{tube}, so that the diffeomorphism $\Psi_+: \Sigma \times [-H_0, H_0] \to (\T^2 \times [-H_0, H_0]) \setminus T$ is given by $\Psi_+(s,x,y)=(t(s,x,y), x,y)$. By
\eqref{eq:comparison-forms-omega} and~\eqref{eq:plug-form}, we have
\[
    \iota_{X_+}(\omega_\Sigma\wedge dy)
    =\omega_\Sigma+d(\mathcal{L}\,dt),
    \qquad
    dt(X_+)=\partial_y t=\frac{1}{\rho(t,x)}>0.
\]
For a sufficiently large constant $C>0$, set
\[
    \gamma_0:=\lambda_\Sigma+C\,dt,\qquad
    \gamma:=\lambda_\Sigma+(C+\mathcal{L})\,dt.
\]
Since $d\gamma=\iota_{X_+}(\omega_\Sigma\wedge dy)$ and
$\gamma(X_+)>0$, the form $\gamma$ is contact with Reeb field
$X_+/\gamma(X_+)$. In particular, its Reeb flow is aperiodic and
has uncountably many trapped trajectories by
Section~\ref{trapping}.

Let $\Phi_W^r: \Sigma \to \Sigma$ be the flow of the Liouville field $W$ on $\Sigma$
defined by $\iota_W\omega_\Sigma=\lambda_\Sigma$, and put
$h:=1+\mathcal{L}/C$. Consider the diffeomorphism $\mathcal{F}: \Sigma \times [-H_0, H_0] \to \Sigma \times [-H_0, H_0]$ given by
\[
    \mathcal{F}(s,x,y)=(s',x',y'),\qquad \textrm{where }
    (s',x')=\Phi_W^{-\log h(s,x,y)}(s,x),
\]
and $y'$ satisfies that $t(s',x',y')=t(s,x,y)$. Since $\log h\to0$ in $C^1$ as $C\to\infty$ and $\mathcal{L}$ vanishes near $\partial P_+$, the map $\mathcal{F}$ is a well-defined diffeomorphism for large $C$, $C^1$-close to the identity and fixed near the
boundary. Moreover, since $(\Phi_W^v)^*\lambda_\Sigma
=e^v\lambda_\Sigma$ and $\lambda_\Sigma(W)=0$, the variable
flow time contributes no extra term. Thus
\[
    \mathcal{F}^*\lambda_\Sigma=\frac{\lambda_\Sigma}{h},
    \qquad \mathcal{F}^*dt=dt,
    \qquad \mathcal{F}^*\gamma_0=\frac{\gamma}{h}.
\]
Therefore, $\gamma=\mathcal{F}^*(F\gamma_0)$, where $F=h\circ \mathcal{F}^{-1}$.

We next construct an embedding of $P_+$ into its interior
pulling $\alpha_\Sigma$ back to a constant multiple of $\gamma_0$. Recall that both $s$ and $t$ are angular coordinates, and they do not have global lifts to real functions with values in $\R$. However, the function $s \mapsto t(s,x,y)-s$ does admit such a real-valued lift, call it $A:P_+\to\R$, vanishing on the incoming torus, so that $dt=ds+dA$. Now, choose a smooth function
$b:\Sigma\to\R$ lifting $s$ near $\partial\Sigma$.
Let $\psi$ be the time-one map of the vector field $V$ defined by $\iota_V\omega_\Sigma=C(ds-db)$.
This field vanishes near $\partial\Sigma$ and, by Cartan's formula,
\(
    \psi^*\lambda_\Sigma=\lambda_\Sigma+C\,ds+dg
\)
for some smooth function $g:\Sigma\to\R$.

Given $\delta > 0$, define the map $\mathcal{E}: \Sigma \times [-H_0, H_0] \to \Sigma \times [-H_0, H_0]$ by
\[
    \mathcal{E}(s,x,y):=
    \left(\Phi_W^{\log\delta}(\psi(s,x)),
    \delta\big(CA(s,x,y)-g(s,x)\big)\right).
\]
Since $\lambda_\Sigma$ is positive on the oriented boundary,
$W$ points outwards along $\partial\Sigma$, so its flow is
defined for all negative times. Hence, for sufficiently small $\delta>0$, the map $\mathcal{E}$ is an embedding of $\Sigma \times [-H_0,H_0]$ into $\operatorname{int}\Sigma\times(-\eta,\eta)$,
and a direct calculation shows that it satisfies
\[
    \mathcal{E}^*\alpha_\Sigma
    =\delta(\lambda_\Sigma+C\,ds+dg+C\,dA-dg)
    =\delta\gamma_0.
\]

Finally, set $f:=F\circ \mathcal{E}^{-1}$ on $\mathcal{E}(P_+)$ and extend it by one
elsewhere. Since $F=1$ near $\partial P_+$, this defines a smooth
positive function with the prescribed support, satisfying $\norm{f-1}_\infty=\norm{\mathcal{L}}_\infty/C<\varepsilon,$ and
\[
    (\mathcal{E} \circ \mathcal{F})^*(f\alpha_\Sigma)=\delta\gamma.
\]
Since the Reeb field is vertical
outside $\mathcal{E}(P_+)$, every trapped entry extends to the lower face
of $P_+$ and no trajectory can return after exiting $\mathcal{E}(P_+)$, proving the result.
\end{proof}

Now, let us consider a compact connected oriented surface $S$ of positive genus and nonempty boundary.

\begin{corollary}\label{reebtrap}
Let $S$ be a compact connected oriented surface of positive genus
with nonempty boundary. There exists a one-form $\nu$ on $S$ with $\nu$ positive on the boundary and such that $\alpha = \nu + dy$ is a contact form on $S \times [a,b]$, so that for every $\varepsilon>0$ and $a<\eta_1 < \eta_2 <b$ there is a smooth
$f>0$ with
\[
  \supp(f-1)\subseteq\operatorname{int} S \times (\eta_1, \eta_2),\quad \textrm{and} \quad \norm{f-1}_\infty<\varepsilon,
\]
such that the Reeb flow of $f\alpha$ is aperiodic and uncountably
many trajectories starting at $y=a$ never reach $y=b$. 
\end{corollary}

\begin{proof}
Choose an orientation-preserving embedding
$j:\Sigma\hookrightarrow\operatorname{int}S$ and an area form $\omega$
on $S$ with $j^*\omega=\omega_\Sigma$. 

Choose a primitive $\nu_0$ for $\omega$ on $S$ whose restriction to $\partial S$
is positive. The closed form $\lambda_\Sigma-j^*\nu_0$ is exact near
$\partial\Sigma$, since this circle bounds $\Sigma$. It therefore
extends to a closed one-form $\xi$ supported in $\operatorname{int}S$. In this manner, the form $\nu:=\nu_0+\xi$ satisfies
$d\nu=\omega$, $j^*\nu=\lambda_\Sigma$ and $\nu>0$ on the oriented
boundary. Furthermore, $\alpha = \nu + dy$ is a contact form on $S \times [a,b]$.

Put $y_0=(\eta_1+\eta_2)/2$ and choose
$\eta > 0$ small. The embedding
\[
  \mathcal{E}:\Sigma\times[-\eta,\eta]\longrightarrow S\times(\eta_1,\eta_2),
  \qquad \mathcal{E}(q,y)=(j(q),y_0+y),
\]
satisfies $\mathcal{E}^*\alpha =\alpha_\Sigma$. Let $\widetilde{f}$ be the function
given by Proposition \ref{prop:reeb-plug} and set $f=\widetilde{f}\circ \mathcal{E}^{-1}$ on
the image of $\mathcal{E}$ and extend by one elsewhere. Then $f$ is smooth,
has the required support and satisfies
$\norm{f-1}_\infty<\varepsilon$. By construction, the Reeb field equals $\partial_y$ outside $\mathcal{E}(\Sigma\times[-\eta,\eta]) \subseteq S\times(\eta_1,\eta_2)$ and around its boundary. Hence, a vertical Reeb orbit hitting the trapped point in $\Sigma \times [-\eta,\eta]$ remains trapped, and any periodic orbit would lie in the plug, proving the desired result.
\end{proof}

\section*{Acknowledgements}
The second and third authors are thankful to Viktor L. Ginzburg for explaining the Hamiltonian Seifert conjecture to them long ago.  The second author gratefully acknowledges the Institute for Advanced Study in Princeton for its hospitality and for providing her with access to the frontier model of ChatGPT during her visits as part of the 2026--2027 Special Year on Conformally Symplectic Dynamics and Geometry.  The fourth author is grateful to the organizers of the AI4Maths Workshop, held at the Max Planck Institute for Mathematics in the Sciences in Leipzig in December 2026, for their hospitality and financial support. It was during this workshop that he was introduced to the ideas that inspired him to design and implement the multi-agent research system used in the initial stages of this work.

\section*{AI use declaration}
The investigation of this problem was guided by the authors' mathematical ideas and proof strategies. To explore several approaches to the conjecture and address the technical difficulties arising in their development, the fourth author designed and implemented a multi-agent research system. 

Within this framework, an initial construction of a smooth volume-preserving aperiodic plug was obtained with assistance from OpenAI's GPT-6.3 Astra. This assistance included the development of the argument comparing two return maps and the technical machinery underlying their realization (Proposition~\ref{cylinder}), which the authors subsequently used to construct the associated plug in its present form
(Sections~\ref{hamproof}--\ref{embed}). Following this initial contribution,
the authors undertook the further development and writing of the main body
of the paper, substantially simplifying and generalizing the original
arguments and extending the construction to the Hamiltonian setting,
thereby obtaining a counterexample to the Hamiltonian Seifert conjecture
in dimension four (Theorem~\ref{ham}).

Further interactions with GPT-6.3 Astra assisted in adapting the
construction to the Reeb setting (Section~\ref{contact}). GPT-6.3 Astra
and Claude Fable 5.2 also assisted in preparing the code for the figures and in the proofreading and revision of the manuscript.

The authors take full responsibility for the content of this manuscript,
including its mathematical correctness and the integrity and accuracy
of its citations.

\bibliographystyle{amsplain}
\bibliography{bibliography}

\end{document}